\documentclass{article}
\usepackage{arxiv}
\usepackage{comment}
\usepackage[utf8]{inputenc} 
\usepackage[T1]{fontenc}    
\usepackage{hyperref}       
\usepackage{url}            
\usepackage{booktabs}       
\usepackage{amsmath}
\usepackage{lipsum}
\allowdisplaybreaks
\usepackage{amsthm}
\usepackage{amsfonts} 
\usepackage{multirow}
\usepackage{nicefrac} 
\usepackage{mathtools}

\usepackage{microtype}      
\usepackage{xcolor}
\usepackage{graphicx}
\usepackage{multicol}
\graphicspath{ {./figs/} }
\usepackage{stmaryrd}
\usepackage{bm}
\usepackage[normalem]{ulem}
\usepackage[tickmarkheight=0.1cm]{todonotes}
\usepackage[ruled,vlined]{algorithm2e}
\usepackage{caption}
\usepackage{subcaption}
\usepackage[toc]{appendix}
\usepackage{enumerate}

\usepackage{multirow}
\usepackage{booktabs}
\usepackage{caption}

\usepackage{diagbox}
\usepackage{array}
\usetikzlibrary{decorations.pathreplacing,patterns}

\numberwithin{equation}{section}
\newtheorem{theorem}{Theorem}[section]
\newtheorem{definition}{Definition}[section]
\newtheorem{lemma}{Lemma}[section]

\newtheoremstyle{iremark}
  {\topsep}   
  {\topsep}   
  {\upshape}  
  {0pt}       
  {\itshape}  
  {.}         
  {5pt plus 1pt minus 1pt} 
  {\thmname{#1}\thmnumber{ \itshape#2}\thmnote{ (#3)}} 

\theoremstyle{iremark}
\newtheorem{remark}{Remark}

\newtheoremstyle{hypothesis}
  {\topsep}                     
  {\topsep}                     
  {\itshape}                    
  {}                            
  {\bfseries}                   
  {}                            
  {5pt plus 1pt minus 1pt}      
  {\thmnumber{#2}\thmnote{ (#3)}} 

\theoremstyle{hypothesis}
\newtheorem{hyp}{Hypothesis}

\hypersetup{
    colorlinks=true, 
    linkcolor=blue, 
    urlcolor=red, 
    citecolor=magenta,
    linktoc=all 
}

\newcommand{\jmh}{{j-\frac{1}{2}}}

\newcommand{\half}{\frac{1}{2}}

\usepackage{caption}
\usepackage{subcaption}

\newcommand{\R}{\mathbb{R}}          
\newcommand{\N}{\mathbb{N}}

\newcommand{\Dj}{D_{j}D_{j+1}}

\newenvironment{frcseries}{\fontfamily{frc}\selectfont}{}

\newcounter{example} 
\renewcommand{\theexample}{\arabic{example}} 

\title{Asymptotic preserving Lagrangian-Eulerian scheme for Nonlocal Conservation Laws}

\author{
Varshini S\\
School of Mathematics\\
Indian Institute of Science Education and Research\\
Thiruvananthapuram, India-695551\\
\texttt{varshinis23@iisertvm.ac.in} \\
\And
Nikhil Manoj \\
Institute of Mathematics\\
University of Wuerzburg\\
Germany\\
\texttt{nikhil.manoj@uni-wuerzburg.de} 
\And
K. ~Sudarshan~Kumar\thanks{Corresponding author} \\
School of Mathematics\\
Indian Institute of Science Education and Research\\
Thiruvananthapuram, India-695551\\
\texttt{sudarshan@iisertvm.ac.in} 
}
\begin{document}
\maketitle
\begin{abstract}
    Lagrangian–Eulerian methods provide an effective framework for accurately approximating solutions of local and nonlocal conservation laws. In this work, we establish the asymptotic preserving property of a fully discrete Lagrangian–Eulerian scheme for nonlocal conservation laws arising in traffic flow in the nonlocal to local limit. The main challenge is to obtain stability estimates that remain uniform as the nonlocal interaction horizon vanishes. We derive a discrete one-sided Lipschitz estimate and establish a maximum principle, monotonicity, and total variation diminishing stability. These estimates yield convergence to the nonlocal solution under mesh refinement, uniformly with respect to the interaction horizon, and convergence to the entropy solution of the local conservation law as the mesh size and horizon vanish simultaneously. Furthermore, the nonlocal scheme coincides exactly with its local counterpart when the interaction horizon is smaller than the mesh size. These results rigorously justify the use of the scheme across nonlocal and local regimes without requiring the mesh to resolve the interaction horizon. Numerical experiments illustrate the convergence results and highlight the importance of quadrature normalization in capturing the correct limiting behavior.
\end{abstract}
\section{Introduction}
Conservation laws with nonlocal fluxes have attracted considerable attention in the recent years owing to their wide range of applications. Unlike the local conservation laws in which flux depends only on the information at the exact position, the nonlocal conservation laws gather information over a spatial neighbourhood. Such models arise in various applications such as vehicular traffic flow \cite{goatin2016,huangkuang2022,bressanshen2020b,blandin2016,chiarello2020,2018Gottlich,GoatinScialanga}, pedestrian and crowd dynamics \cite{colomboGaravelloMercier2012,colombo2012nonlocal,burgergoatininzunza2020}, sedimentation \cite{burger2016,betancourt2011,chalons2018high}, in biologically inspired models \cite{eftimie2012hyperbolic,gwiazda2010nonlinear}, supply chains \cite{armbruster2006continuum,gugat2015analysis}, granular flow \cite{amadori2012integro}, weakly coupled oscillations \cite{amadori2017global}, vortex dynamics \cite{baker1996analytic} and in the industries \cite{Rossi2019WellposednessOA,skorych2017novel}. The analytical properties of nonlocal conservation laws have been extensively investigated, particularly in view of the mathematical challenges arising due to the presence of nonlocal interactions. The well-posedness of these models under various assumptions on the flux, the nonlocal kernel, and the initial data has been established in \cite{amorim2015,blandin2016,ColomboCrippa2021,bressanshen2020b,goatin2016,Rossi2019WellposednessOA} and the regularity of the solution is studied in \cite{berthelin2019,schaeffer1973regularity}. Furthermore, the relationship between the nonlocal models and their local counterparts, in particular the convergence of the solutions to the nonlocal model to the solutions of corresponding local models as the nonlocal interaction vanishes is presented in \cite{coclite2024oleinik,colombocrippa2023,ColomboCrippa2021,colombocrippa2019}. Related studies have also addressed nonlocal balance laws \cite{keimer2017,ColomboRossiBordo,Keimer2018,KeimerPflug2017,ColomboMercierRosini}, models involving pairwise interactions \cite{du-qiang-lefloch2017}, the asymptotic stability of uniform flows \cite{huang2022stability,goodman1986nonlinear}, traveling wave solutions \cite{shen2019,riddershen2019,achleitner2018asymptotic,baleanu2018traveling}; see also the references therein. The numerical analysis of nonlocal equations have made significant progress. First-order finite volume schemes were  studied \cite{blandin2016,goatin2016, friedrich2018}, where the convergence of the schemes to the weak entropy solution was established for a fixed nonlocal horizon interaction $\eta $. Second-order methods were analyzed in \cite{gowda2023, Nikhil2026} and higher-order methods based on discontinuous Galerkin, CWENO schemes have been proposed in \cite{chalons2018,friedrich2019CWENO}. A general framework covering a broad class of numerical fluxes was presented in \cite{friedrich2023}.

\par In this work, we focus on the application of nonlocal conservation laws to traffic flow modeling \cite{goatin2016, huangkuang2022}. The classical local Lighthill-Richards-Whitham (LWR) model \cite{LighthillWhitham} describes the traffic density on a road by the local conservation law 
\begin{align}\label{eq:lelocalmodel}
    \partial_t\rho(t,x)+\partial_x(\rho(t,x) v(\rho(t,x)))=0,
\end{align}
for a density $\rho=\rho(t,x)$ and a velocity $v=v(\rho(t,x))$. In this model, the velocity of each vehicle depends only on the density at its exact position. A more realistic assumption is that drivers adjust the vehicle's velocity by considering the traffic ahead of them. This leads to nonlocal Lighthill-Richards-Whitham (LWR) model \cite{blandin2016} given by 
\begin{align}\label{eq:lenonlocalmodel}
    \partial_t\rho(t,x)+\partial_x(\rho(t,x) v(\rho*w_\eta)(t,x))=0, \ x\in \mathbb{R}, t>0,
\end{align}
for a density $\rho=\rho(t,x)$ and the velocity depends on a weighted average of density over a road segment of length $\eta>0,$ ahead of the vehicle. This weighted average is given by the downstream convolution defined as
\begin{align}\label{eq:leconvolution}
    (\rho*w_\eta)(t,x)=\int_x^{x+\eta}\rho(t,y)w_\eta(y-x)dy,
\end{align}
where $w_\eta$ is the nonlocal rescaled kernel function of the form $w_\eta(s)=\frac{1}{\eta}w(\frac{s}{\eta})$ for $s\in [0,\eta]$. The nonlocal model \eqref{eq:lenonlocalmodel} is solved with the initial condition 
\begin{align}\label{eq:leinitialcondition}
    \rho(0,x)=\rho_0(x), \, \ \ x\in \mathbb{R}
\end{align}
where $\rho_0:\mathbb{R}\rightarrow[0,1]$ represents the initial traffic density. When $\rho_0\equiv 0$, the roads are empty; whereas $\rho_0\equiv 1$ corresponds to fully congested traffic.

\par An interesting analytical question arises for the equation \eqref{eq:lenonlocalmodel} in the regime where $\eta \rightarrow0$ and the kernel $w_\eta$ concentrates at the origin and approaches the Dirac mass: Does the entropy solution to the nonlocal model \eqref{eq:lenonlocalmodel} converge to the entropy solution of the corresponding local model \eqref{eq:lelocalmodel} as $\eta \rightarrow0$? Positive answers to this question were first obtained for exponential kernels under an assumption that the initial data are bounded away from zero \cite{bressanshen2020} and were later extended to broader classes of kernels under an additional one-sided Lipschitz condition \cite{ColomboCrippa2021}. Counterexamples in \cite{ColomboCrippa2021} show that without the positivity assumption the total variation blows-up. The analytical difficulties associated with the nonlocal-to-local limit also have important implications for the numerical approximation of these models. A limitation of the existing literature on numerical schemes for nonlocal problems is that most of the analyses are carried out for a fixed horizon parameter $\eta$. As a result, the stability estimates for numerical schemes depend on the horizon parameter $\eta$, which limits the uniform validity of the results in the limit $\eta \rightarrow 0$. This dependence becomes a major challenge in the numerical study of the model when both the nonlocal horizon and mesh parameters tends to zero simultaneously.

\par To address this, the notion of the asymptotic preserving property of numerical schemes was introduced in \cite{tian2014,tian2020}. A family of discretizations are said to satisfy the \emph{asymptotic preserving property} if the numerical solution of the nonlocal model corresponding to a mesh of size $h$ denoted by $\rho^{\eta}_h$ converge to the nonlocal solution $\rho^{\eta}$ as $h \rightarrow 0$, uniformly in $\eta$, and, in the simultaneous limit $h,\eta \rightarrow 0$, converge to the entropy solution $\rho^0$ of the local model. In the context of traffic flow, a study of asymptotic compatibility for a class of first-order finite volume schemes applied to the nonlocal LWR model was carried out in \cite{kuang2023} for Lax-Friedrichs-type and Godunov-type numerical fluxes. A key ingredient of their analysis is a discrete one-sided Lipschitz estimate that remains uniform as $\eta \to 0$, which was then used to prove the monotonicity and the total variation diminishing property of the scheme under the assumption that the initial data is uniformly positive. Their results are restricted to finite volume schemes with specific form of fluxes, and whether this property extends to other classes of numerical methods remains an open question.

\par
In this paper, we investigate the asymptotic preserving property of the Lagrangian--Eulerian scheme presented in \cite{abreu2024} for the nonlocal traffic flow model \eqref{eq:lenonlocalmodel}. Lagrangian-Eulerian methods have been widely used in the study of transport related problems for several years. Their development can be traced back to the modified method of characteristics \cite{douglas1982} and the Lagrangian-Eulerian localized adjoint methods \cite{celia1990} which were developed for the convection-diffusion problems to obtain fast, accurate and stable numerical approximations. In \cite{douglas2000,douglas2000b}, a locally conservative Lagrangian-Eulerian method was introduced for the nonlinear transport in porous media. This was later extended to parabolic equations \cite{douglas2001} and linear transport problems \cite{aquino2010}. Fully discrete Lagrangian-Eulerian schemes were introduced in \cite{abreu2018}, developed for conservation laws and balance laws (see \cite{abreu2017,abreu2019}). Furthermore, semi-discrete Lagrangian-Eulerian scheme has been developed for multidimensional scalar conservation laws and systems of conservation laws in \cite{abreu2022}. Other semi-discrete approaches for nonlinear conservation laws can be found in \cite{huang2016}. In recent years, Lagrangian-Eulerian schemes have been employed to investigate the transport equation with nonlocal velocity \cite{abreu20221d} and the nonlocal flux arising in traffic model \cite{abreu2024}. Another type of Lagrangian scheme for nonlocal traffic models is the Lagrangian-anti-diffusive remap scheme; see \cite{chiarello2020,osorio2020} and the references therein.  

\par The construction of Lagrangian--Eulerian schemes are based on the cell-centered finite volumes whose lateral boundaries are the curves along which the flux vanishes. 
This construction avoids the use of Riemann solvers and yields a CFL (Courant-Friedrichs-Lewy) condition that is independent of the derivative of fluxes. In \cite{abreu2024}, the authors proved the convergence of the numerical solution to the unique entropy solution. However, the total variation bound they derived depends on the kernel parameter $\eta$ and blows up as $\eta \rightarrow0$ and the identification of this limit depends on the assumption that $\rho^{\eta}$ has a uniform total variation bound in $\eta$, which was verified only numerically. In \cite{friedrich2025control}, the same scheme was employed to study the optimal control problems in the nonlocal-to-local limit. The authors proved the singular limit $\eta \rightarrow 0$ for a fixed mesh parameter and showed that, when the nonlocal horizon parameter is within a single mesh, the nonlocal scheme coincides with its local counterpart, and the simultaneous limit of both parameters to zero was supported only through numerical experiments.

The aim of the present work is to establish the asymptotic preserving property of the Lagrangian-Eulerian scheme for nonlocal conservation laws arising in traffic flow. Under an appropriate CFL condition, we establish a maximum principle and derive stability estimates that are uniform with respect to the nonlocal interaction horizon $\eta$. These estimates yield convergence of the numerical solutions to the entropy solution of the nonlocal model as the mesh parameter tends to zero, uniformly in $\eta$. Furthermore, we establish convergence to the entropy solution of the corresponding local model when the mesh size and the nonlocal interaction horizon tend to zero simultaneously. We also show that, when the interaction horizon is smaller than the mesh size, the nonlocal scheme coincides exactly with its local counterpart. Finally, numerical experiments are presented to validate the theoretical results and illustrate the asymptotic preserving property of the scheme.
\begin{figure}[h!]
\centering
\begin{tikzpicture}[>=stealth, node distance=3cm, scale=1, transform shape]

\node (A) at (0,2) {$\rho^{\eta}_h$};
\node (B) at (6,2) {$\rho^{0}_h$};
\node (C) at (0,0) {$\rho^{\eta}$};
\node (D) at (6,0) {$\rho^0$};

\draw[->] (A) -- (B) 
    node[midway, above] {$\eta \to 0$};

\draw[->] (C) -- (D) 
    node[midway, above] {$\eta \to 0$};

\draw[->] (A) -- (C) 
    node[midway, left] {$h \to 0$};

\draw[->] (B) -- (D) 
    node[midway, right] {$h \to 0$};

\draw[->] (A) -- (D) 
    node[midway, above] {$\qquad \quad \eta \to 0,\, h \to 0$};

\end{tikzpicture}
\end{figure}
\par Here, $\rho^{\eta}_h$ and $\rho^0_\eta$ denote the numerical solution of the nonlocal and local model respectively, while $\rho^\eta$ and $\rho^0$ denote the corresponding continuous solutions.
\par The article is organized as follows: In Section ~\ref{prelims}, we introduce the notations and hypotheses and define the weak and entropy solutions of interest. The  Lagrangian–Eulerian scheme is described in Section ~\ref{sec:scheme}. The maximum principle for the proposed scheme is established in Section  ~\ref{sec:Maximum principle}, followed by the monotonicity and TVD property in Section ~\ref{sec:Monotonicity and TVD}. The main results are proved in Section \ref{sec:Asym.Conv.}, and numerical experiments are presented in Section ~\ref{sec:Exp.}.  
\section{Preliminaries}\label{prelims}
\subsection{Notations}
We use the following notations throughout the paper: For $x\in \mathbb{R}$, the notations  $\lfloor x \rfloor$ and $\lceil x\rceil$ denote the greatest and smallest integer functions, respectively. We write $||\cdot||:=||\cdot||_{\mathrm{L}^\infty}$. For any function $f:\R \rightarrow\R,$ $\mathrm{TV}(f)$ denotes the total variation of $f.$ We denote by $C^1$ the space of continuously differentiable functions and by $C_c^1([0,\infty)\times \mathbb{R})$ the space of continuously differentiable function with compact support in $([0,\infty)\times \mathbb{R}).$

\subsection{Hypotheses}\label{LEassumptions}
Throughout this paper, we impose the following assumptions.
\begin{hyp}\label{Hyp1}
The initial datum $\rho_0\in L^\infty(\mathbb{R})$
has bounded total variation and satisfies
\[
0\leq \rho_0(x)\leq 1
\quad \text{for a.e. }x\in\mathbb{R}.
\]
\end{hyp}
\begin{hyp}\label{Hyp2}
The kernel $w\in C^1([0,1])$ is nonnegative,
strictly decreasing, and satisfies the normalization
condition
\[
\int_0^1 w(s)\,ds=1.
\]
\end{hyp}

\begin{hyp}\label{Hyp3}
The velocity function is given by
\[
v(\rho)=1-\rho.
\]
\end{hyp}

\begin{hyp}\label{Hyp4}
There exist constants $\rho_{\min}>0$ and $L>0$
such that the initial datum satisfies
\begin{align}\label{assump:leinitial}
\begin{aligned}
    \rho_0(x)&\geq\rho_{\min},
\\
\frac{\rho_0(y)-\rho_0(x)}{y-x}
&\geq -L,
\qquad x<y,
\end{aligned}
\end{align}
for all $x,y\in\mathbb{R}.$
\end{hyp}

\subsection{Weak and entropy solutions}
In general, the solutions to \eqref{eq:lenonlocalmodel} need not be smooth, which motivates the introduction of weak solution. The existence and uniqueness of weak solutions for a broad class of nonlocal kernels, velocity functions, and the initial data have be established in the \cite{blandin2016,goatin2016,GoatinScialanga}. We recall the definitions of weak and entropy solutions below. 
\begin{definition}[Weak solution]
\begin{enumerate}
    \item A function $\rho \in L^\infty([0,\infty)\times \mathbb{R})$ is a weak solution of the local model \eqref{eq:lelocalmodel} if
     \begin{align}\label{eq:localweaksolution}
        \int_{0}^{\infty}\int_\mathbb{R}(\rho\partial_t\varphi+\rho v(\rho)\partial_x\varphi)(t,x)\,dxdt+\int_{\mathbb{R}}\rho_0(x)\varphi(0,x)\,dx=0,
    \end{align}
    for all $\varphi \in C_c^1([0,\infty)\times \mathbb{R})$.
    
    \item A function $\rho \in L^\infty([0,\infty)\times \mathbb{R})$ is a weak solution of the nonlocal model \eqref{eq:lenonlocalmodel} if 
        \begin{align}\label{eq:nonlocalweaksolution}
            \int_{0}^{\infty}\int_\mathbb{R}(\rho\partial_t\varphi+\rho v(\rho*w_\eta)\partial_x\varphi)(t,x)\,dxdt+\int_{\mathbb{R}}\rho_0(x)\varphi(0,x)\,dx=0
        \end{align}
    for all $\varphi \in C_c^1([0,\infty)\times \mathbb{R})$, where $\rho *w_\eta$ is defined as in \eqref{eq:leconvolution}.
\end{enumerate}
\end{definition}

\begin{definition}[Entropy solution]
    \begin{enumerate}
        \item A function $\rho \in L^\infty([0,\infty)\times \mathbb{R})$ is called the entropy solution of the local model \eqref{eq:lelocalmodel} if it is a weak solution and  satisfies the Oleinik entropy condition, for $x,y \in \mathbb{R}$
    \begin{align}\label{eq:leentropy}
        \frac{\rho(t,y)-\rho(t,x)}{y-x}\ge \frac{-1}{2t}, \ \forall x\ne y,\, t>0.
    \end{align}
    
        \item A function $\rho \in L^\infty([0,\infty)\times \mathbb{R})$ is an entropy solution of the nonlocal model \eqref{eq:lenonlocalmodel} if 
        \begin{align}
             \int_0^\infty&\int_{\mathbb R}\Big(|\rho-\kappa|\,\partial_t\varphi
    +\operatorname{sgn}(\rho-\kappa)(\rho-\kappa)\,v(\rho*w_{\eta})\,\partial_x\varphi \nonumber\\
    &-\operatorname{sgn}(\rho-\kappa)\,\kappa\,v'(\rho*w_{\eta})\partial_x(\rho*w_{\eta})\,\varphi\Big)(t,x)\,dx\,dt  +\int_{\mathbb R}|\rho_0(x)-\kappa|\,\varphi(0,x)\,dx\ \ge0,
        \end{align}
        for all $\kappa \in \R$ and $\varphi \in C_c^1([0,\infty)\times \mathbb{R}),$ where $\operatorname{sgn}$ is the sign function.  
    \end{enumerate}
\end{definition}

\section{Numerical scheme}\label{sec:scheme}
We consider a Lagrangian--Eulerian (LE) finite volume scheme,
originally introduced in \cite{abreu2024}, for the numerical
approximation of the nonlocal LWR model \eqref{eq:lenonlocalmodel}.
Let $h>0$ and $\Delta t>0$ denote the spatial and temporal mesh
sizes, respectively. We partition the computational domain into
space-time cells $C_j\times \tau^n$, where
\[
C_j:=[x_{j-\half},x_{j+\half}), \qquad
\tau^n:=[t^n,t^{n+1}), \qquad
j\in\mathbb{Z},\ n\geq 0.
\]
Here, the spatial grid points and time levels are defined by
\[
x_j=jh,\qquad
x_{j\pm\half}=(j\pm\half)h,\qquad
t^n=n\Delta t.
\]

We define an approximate solution \eqref{eq:lenonlocalmodel} as pieceswise constant function, given by
\begin{align}\label{eq:lenumericalsolution}
\rho^{\eta}_h(t,x)
=
\sum_{j\in\mathbb{Z}}\sum_{n=0}^{\infty}
\rho_j^n\,\mathbf{1}_{C_j\times\tau^n}(t,x),
\end{align}
where $\rho_j^n$ denotes the numerical approximation of the
cell average over $C_j$ at time $t^n$, and
$\mathbf{1}_{C_j\times\tau^n}$ is the indicator function
of the space-time cell $C_j\times\tau^n.$

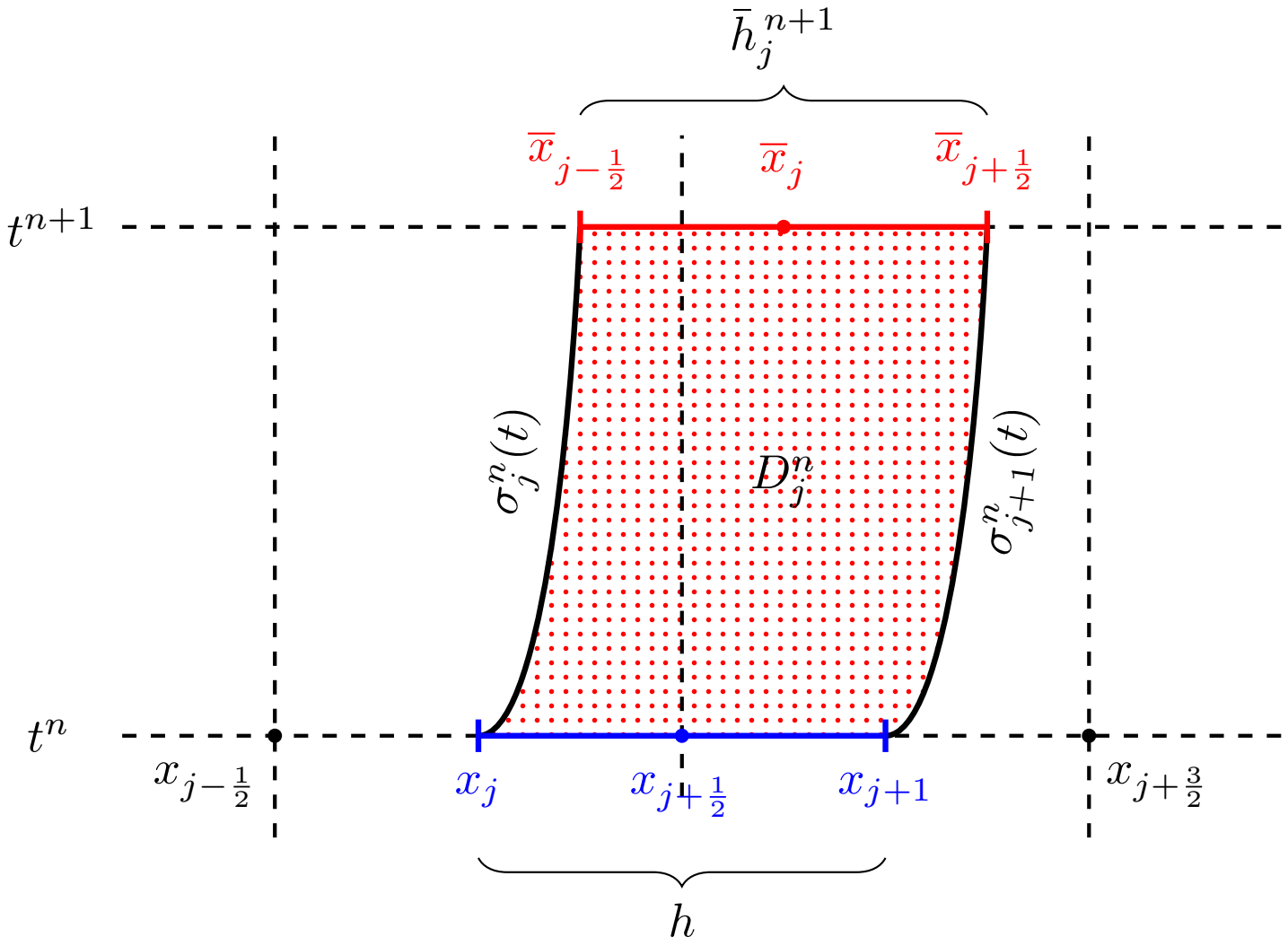
\begin{figure}[htbp]
  \centering
  \begin{tikzpicture}[x=1.5cm,y=1.5cm,>=stealth]
    \fill[pattern=dots, pattern color=red]
      (1,0) .. controls (1.3,0) and (1.45,1.4) .. (1.5,2.5) -- (3.5,2.5).. controls (3.45,1.4) and (3.3,0) .. (3,0) -- cycle;
     \node at (2.5,1.25) {$D_j^n$};
     
    \draw[dashed, thick] (-0.75,0)   -- (5,0);
    \draw[dashed, thick] (-0.75,2.5) -- (5,2.5);
     \node[anchor=west] at (-1.3,0)   {$t^n$};
    \node[anchor=west] at (-1.4,2.5) {$t^{n+1}$};
    \draw[dashed, thick] (0,-0.5) -- (0,3);
    \draw[dashed, thick] (2,-0.3) -- (2,2.95);
    \draw[dashed, thick] (4,-0.5) -- (4,3);

    \draw[black, very thick]
      (1,0) .. controls (1.3,0) and (1.45,1.4) .. (1.5,2.5);
    \draw[black, very thick]
      (3,0) .. controls (3.3,0) and (3.45,1.4) .. (3.5,2.5);

    \node[black, rotate=82] at (1.18,1.35) {$\sigma_j^n(t)$};
    \node[black, rotate=82] at (3.62,1.25) {$\sigma_{j+1}^n(t)$};
    \draw[blue, very thick] (1,0) -- (3,0);
    \draw[blue, very thick] (1,-0.08) -- (1,0.08);
    \draw[blue, very thick] (3,-0.08) -- (3,0.08);
    \fill[blue] (2,0) circle (1.5pt);

    \fill (0,0) circle (1.5pt);
    \fill (4,0) circle (1.5pt);

    \node[below left]  at (0,-0.05) {$x_{j-\frac12}$};
    \node[below, blue] at (1,-0.1)  {$x_j$};
    \node[below, blue] at (2,-0.1)  {$x_{j+\frac12}$};
    \node[below, blue] at (3,-0.1)  {$x_{j+1}$};
    \node[below right] at (4,-0.05) {$x_{j+\frac32}$};
    \draw[red, very thick] (1.5,2.5) -- (3.5,2.5);
    \draw[red, very thick] (1.5,2.42) -- (1.5,2.58);
    \draw[red, very thick] (3.5,2.42) -- (3.5,2.58);
    \fill[red] (2.5,2.5) circle (1.5pt);

    \node[above, red] at (1.5,2.6) {$\overline{x}^{}_{j-\frac12}$};
    \node[above, red] at (2.5,2.6) {$\overline{x}^{}_{j}$};
    \node[above, red] at (3.5,2.6) {$\overline{x}^{}_{j+\frac12}$};
    \draw[decorate, decoration={brace, amplitude=6pt}]
      (1.5,3.05) -- (3.5,3.05)
      node[midway, above=6pt] {$\bar{h}_j^{\,n+1}$};

    \draw[decorate, decoration={brace, amplitude=6pt, mirror}]
      (1,-0.6) -- (3,-0.6)
      node[midway, below=6pt] {$h$};

  \end{tikzpicture}
  \caption{Cell-centered finite volume $D_j^n$ }
  \label{fig:noflowcurves}
\end{figure}

The initial cell averages are obtained by
\begin{align}\label{eq:leinitialdata}
\rho_j^0
=
\frac{1}{h}\int_{C_j}\rho_0(x)\,dx,
\qquad j\in\mathbb{Z}.
\end{align}
Writing the nonlocal model \eqref{eq:lenonlocalmodel} in the divergence form as
\begin{align}\label{eq:divergence}
    \nabla_{t,x} \cdot\left(\begin{matrix}
        \rho(t,x)\\
        \rho v(\rho*w_\eta)(t,x)
    \end{matrix}\right)=0,
\end{align} 
we define a curve $x=\sigma(t)$ to be a  \emph{no-flow curve}  if the flux vector is tangent to the curve, i.e \begin{align}\label{eq:noflowcondition}(\rho,\rho v(\rho*w_\eta))\cdot\textbf{n}=0\end{align} along the curve, where $\mathbf{n}$ denotes a normal vector
to the curve. The construction of the LE finite volume scheme
is based on these no-flow curves. To this end, for each pair of consecutive
cell centers $x_j$ and $x_{j+1}$, we define the finite volume
\begin{align}
    D_j^n=\left\{(x,t): \sigma_j^n(t)\le x\le \sigma_{j+1}^n(t), \ t^n\le t\le t^{n+1}\right\},
\end{align}
where $\sigma_j^n(t)$ is a parametrized no-flow curve satisfying $\sigma_j^n(t^n)=x_j,$ see Figure ~\ref{fig:noflowcurves}. 
Since $\displaystyle (\frac{d \sigma_j}{dt}, 1)$ is a tangent vector to the no-flow curve, \eqref{eq:noflowcondition} gives 
\begin{equation}\label{noflowcurves}
\begin{cases}
\displaystyle
\frac{d\sigma_j^n(t)}{dt}
=
v\bigl((\rho*w_\eta)(t,\sigma_j^n(t))\bigr),
& t^n < t \leq t^{n+1},\\[6pt]
\sigma_j^n(t^n)=x_j.
\end{cases}
\end{equation}
Applying the explicit Euler method to \eqref{noflowcurves},
we obtain
\begin{align*}
\sigma_j^n(t^{n+1})
&\approx \sigma_j^n(t^n)
+\Delta t\,\frac{d\sigma_j^n(t^n)}{dt}\\
&=x_j+\Delta t\,v_j^n,
\end{align*}
where $v_j^n$ denotes the numerical approximation of
$v(\rho*w_\eta)$ at $(t^n,x_j)$.
Thus, the endpoints of the moving cells are approximated as
\begin{align*}
\bar x_{j-\half}
&=x_j+\Delta t\,v_j^n,\quad
\bar x_{j+\half}
=x_{j+1}+\Delta t\,v_{j+1}^n,
\end{align*}
and  the width of the moving cell is given by
\begin{align}\label{eq:hwidth}
\bar h_j^{n+1}
&=\bar x_{j+\half}
-\bar x_{j-\half}
=h+\Delta t\left(v_{j+1}^n-v_j^n\right).
\end{align}

Applying the divergence theorem to
\eqref{eq:divergence} over the space-time control volume
$D_j^n$, and using the no-flow condition on its lateral
boundaries, we obtain the local conservation of mass
\begin{align}\label{eq:massconserved}
\int_{x_j}^{x_{j+1}}\rho(t^n,x)\,dx
=
\int_{\bar x_{j-\half}}^{\bar x_{j+\half} }
\rho(t^{n+1},x)\,dx.
\end{align}
We denote the cell averages on the fixed and moving grids
by
\begin{align*}
\rho_j^n
&=
\frac{1}{h}
\int_{x_{j-\half}}^{x_{j+\half}}
\rho(t^n,x)\,dx,\quad\quad
\bar\rho_j^{n+1}
=
\frac{1}{\bar h_j^{n+1}}
\int_{\bar x_{j-\half}}^{\bar x_{j+\half}}
\rho(t^{n+1},x)\,dx,
\end{align*}
respectively. Approximating the mass in the initial
interval $[x_j,x_{j+1}]$ using the piecewise constant
reconstruction and employing \eqref{eq:massconserved},
we obtain the Lagrangian update
\begin{align}\label{eq:Lagapprox}
\bar\rho_j^{n+1}
=
\frac{h}{\bar h_j^{n+1}}
\left(\frac{\rho_j^n+\rho_{j+1}^n}{2}\right).
\end{align}

Since the approximate solution is computed on the moving grid, it
must be projected back onto the original fixed grid $C_j$. Let $\bar\rho^{n+1}(x)$ denote the piecewise constant approximate
solution on the moving grid, taking the value $\bar\rho_j^{n+1}$
on the corresponding cell. The cell average on $C_j$ is then
defined by 
\begin{align*}
\rho_j^{n+1}
&=\frac{1}{h}\int_{x_{j-\half}}^{x_{j+\half}}
\bar\rho^{n+1}(x)\,dx\\
&=\frac{1}{h}\int_{x_{j-\half}}^{\bar x_{j-\half}}
\bar\rho^{n+1}(x)\,dx
+\frac{1}{h}\int_{\bar x_{j-\half}}^{x_{j+\half}}
\bar\rho^{n+1}(x)\,dx \\
&=\frac{1}{h}\left[
\bar\rho_{j-1}^{n+1}
\left(\frac{h}{2}+\Delta t\,v_j^n\right)
+\bar\rho_j^{n+1}
\left(\frac{h}{2}-\Delta t\,v_j^n\right)
\right].
\end{align*}
Substituting \eqref{eq:Lagapprox} into the above expression
and simplifying, we obtain the Lagrangian--Eulerian scheme
for the nonlocal conservation law \eqref{eq:lenonlocalmodel}:
\begin{align*}
\rho_j^{n+1}
&=\frac{\rho_{j-1}^n+2\rho_j^n+\rho_{j+1}^n}{4}+\frac{\Delta t}{4}
\left[
\frac{(v_{j-1}^n+v_j^n)
(\rho_{j-1}^n+\rho_j^n)}
{\bar h_{j-1}^{n+1}}
-
\frac{(v_j^n+v_{j+1}^n)
(\rho_j^n+\rho_{j+1}^n)}
{\bar h_j^{n+1}}
\right].
\end{align*}
Using the expression for the moving cell width
\eqref{eq:hwidth}, the scheme can be written in the
conservative form
\begin{align}
\label{eq:leconservativescheme}
\rho_j^{n+1}
=\rho_j^n-\lambda
\left(F_{j+\half}^n-F_{j-\half}^n\right),
\end{align}
where $\lambda=\Delta t/h>0$ is fixed and the numerical
flux is given by
\begin{align}
\label{eq:numflux}
F_{j+\half}^n
&=\frac{\rho_j^n-\rho_{j+1}^n}{4\lambda}
+\frac{1}{4}
\frac{(v_j^n+v_{j+1}^n)
(\rho_j^n+\rho_{j+1}^n)}
{1+\lambda(v_{j+1}^n-v_j^n)}.
\end{align}
\begin{remark}We assume \begin{align}\label{eq:CFLcond}
    \lambda|v_j^n|\le \frac{1}{8}, \ \forall j,n.
\end{align}
Then we have $|\bar x_\jmh-x_j^n|=\Delta t|v_j^n|\le \frac{h}{8}$, so the no flow curves do not cross each other and 
$\bar x_{\jmh}\in C_j$.
\end{remark}
\subsection{Approximation of the convolution term}

We primarily consider the linear velocity function
$v(\rho)=1-\rho$. Accordingly, its numerical approximation
is given by
\[
v_j^n=1-q_j^n,
\]
where $q_j^n$ approximates the nonlocal density
$(\rho*w_\eta)(t^n,x_j)$ and is defined by
\begin{align}\label{eq:quadnonlocal}
q_j^n
:=\sum_{k=0}^{N-1}w_k\rho_{j+k}^n
\approx
\int_0^\eta
\rho^{\eta}_h(t^n,x_j+s)w_\eta(s)\,ds.
\end{align}
Here, $N=\lceil\eta/h\rceil$ denotes the number of
intervals involved in the quadrature and
\begin{align*}
    w_k\approx \int_{I_k} w_\eta(s) ds, k\in \{0,1,\cdots, N-1\},
\end{align*}
where
$I_k=[kh,\min\{(k+1)h,\eta\}].$
We  impose the following hypothesis on the quadrature rule for the convolution terms.
\begin{hyp}\label{Hyp5}
The terms
$\{w_k\}_{k=0}^{N-1}$ satisfy
the normalization condition
\begin{align}\label{cond:normalisation}
\sum_{k=0}^{N-1}w_k=1.
\end{align} and 
\begin{align}\label{assump:lequad1}
\begin{aligned}    
w_\eta(kh)h
&\geq w_k
\geq w_\eta((k+1)h)h,
\qquad k=0,\ldots,N-1,\\
w_k
&\leq w(0)\frac{h}{\eta},
\qquad k=0,\ldots,N-1,\\
w_k+w_{k+1}
&\leq 2w(0)\frac{h}{\eta},
\qquad k=0,\ldots,N-2,\\
w_k-w_{k+1}
&\geq c\left(\frac{h}{\eta}\right)^2,
\qquad k=0,\ldots,N-2,
\end{aligned}
\end{align}
where $c>0$ is a constant depending only on
the kernel $w.$
\end{hyp}
\begin{remark}\label{eq:quadratureweights}
We consider the following choices of quadrature weights:
\begin{enumerate}
\item \textit{Exact integration of the kernel:}
\[
w_k
=
\int_{I_k}
w_\eta(s)\,ds.
\]

\item \textit{Normalized left endpoint rule:}
\[
w_k
=
\frac{w_\eta(kh)}
{\displaystyle\sum_{\ell=0}^{N-1}
w_\eta(\ell h)}.
\]
\end{enumerate}
\end{remark}
In both cases, we have 
\begin{align}
    0&\le w_k \le 1, \label{wbound}\\
    w_0&\ge w_1\ge \cdots \ge w_{N-1}\ge 0, \label{eq:decweights}
\end{align}
and satisfy
\eqref{cond:normalisation}, provided that $w_\eta$ is
nonnegative, normalized, and the denominator in the
second rule is positive.

\begin{remark}
For the linear velocity function $v(\rho)=1-\rho$,
the numerical flux \eqref{eq:numflux} reduces to
\begin{align}\label{eq:lesimplifiedflux}
F_{j+\half}^n
&=
\frac{\rho_j^n}{2\lambda}
-
\frac{\rho_j^n+\rho_{j+1}^n}{\lambda}
A(q_j^n,q_{j+1}^n),
\end{align}
where
\begin{equation}\label{eq:A}
    A(a,b)=\frac{1-2\lambda+2\lambda a}
{4\bigl(1+\lambda(a-b)\bigr)}.
\end{equation}
Taking into account the stencil associated with the
quadrature approximation \eqref{eq:quadnonlocal},
the conservative scheme \eqref{eq:leconservativescheme}
can be written as
\[
\rho_j^{n+1}
=
H(\rho_{j-1}^n,\rho_j^n,\ldots,\rho_{j+N}^n),
\]
where $H$ is a function of $N+2$ cell averages.
For notational convenience, set
\[
S_j:=\rho_j^n+\rho_{j+1}^n,
\qquad
A_j:=A(q_j^n,q_{j+1}^n).
\]
Substituting \eqref{eq:lesimplifiedflux} into
\eqref{eq:leconservativescheme}, we obtain
\begin{align}\label{eq:leschemecompact}
H(\rho_{j-1}^n,\ldots,\rho_{j+N}^n)
=
\frac{S_{j-1}}{2}
+S_jA_j-S_{j-1}A_{j-1}.
\end{align}
\end{remark}

\section{Maximum principle}\label{sec:Maximum principle}
In this section, we establish a maximum principle for the
numerical solution \eqref{eq:lenumericalsolution}.
Throughout, we assume $0<\lambda\le\half$,
and introduce the following notation and corresponding bounds,
valid for $0\le q_j^n\le1$:
\begin{align}\label{eq:abD}
\begin{aligned}
a_j&:=1+2\lambda-2\lambda q_j^n,
&&1\le a_j\le 1+2\lambda,\\
b_j&:=1-2\lambda+2\lambda q_j^n,
&&1-2\lambda\le b_j\le1,\\
D_j&:=1+\lambda(q_j^n-q_{j+1}^n),
&&1-\lambda\le D_j\le1+\lambda.
\end{aligned}
\end{align}

We begin with an auxiliary lemma, whose proof is
deferred to Appendix~\ref{appendixbasiclemma}.
\begin{lemma}\label{lemma:basiclemma}
    Let $0\le a,b\le1$ and assume that $\rho_{\min}\le\rho_j^n\le1$ for all $j\in\mathbb{Z}$. Then for the terms $A$ in \eqref{eq:A} and $S_j$ in \eqref{eq:leschemecompact} satisfy the following bounds:
  
        \begin{align}\label{eq:bound}
         \begin{aligned}
            &\frac{1-2\lambda}{4(1+\lambda)}\le A(a,b)\le\frac{1}{4(1-\lambda)} \quad \mbox{ and } \
           & 2\rho_{\min}\le S_j\le2.
          \end{aligned}
        \end{align}
\end{lemma}
The proof of the maximum principle relies on several
additional auxiliary lemmas, which we establish below.

\begin{lemma}\label{Lemma:Anondec}
    For $0\le a, b\le 1$, the quantity $A$ in \eqref{eq:A}
    is non-decreasing in each of its argument.
    \begin{proof} 

    Computing the partial derivatives of $A,$ it is easy to observe that  
\begin{align*}
            \frac{\partial A(a,b)}{\partial a}=\frac{\lambda(1+2\lambda-2\lambda b)}{4(1+\lambda(a-b))^2}\ge 0, \  \frac{\partial A(a,b)}{\partial b}=\frac{\lambda(1-2\lambda+2\lambda a)}{4(1+\lambda(a-b))^2}\ge 0.
        \end{align*}
    This completes the proof.
    \end{proof}
    \end{lemma}

\begin{lemma}\label{eq:qlebound1}
Assume the quadrature weights satisfy \eqref{eq:decweights}. Then the following hold:
\begin{enumerate}
    \item If $\rho_{j-1}^n=\rho_{\min}$ and
    $\rho_{j+k}^n\ge\rho_{\min}$ for $k=0,\ldots,N-1$,
    then $q_j^n\ge q_{j-1}^n$.
    
    \item If $\rho_{j-1}^n=\rho_{\max}$ and
    $\rho_{j+k}^n\le\rho_{\max}$ for $k=0,\ldots,N-1$,
    then $q_j^n\le q_{j-1}^n$.
\end{enumerate}
\end{lemma}

\begin{proof}
We recall that the Abel's summation by parts formula  for any two finite sequences  $(a_k)_{k=0}^{N}$ and $(b_k)_{k=0}^{N}$ gives
\begin{align*}
    \sum_{k=0}^{N}a_kb_k = a_NB_N-\sum_{n=0}^{N-1}B_n(a_{n+1}-a_n),
\end{align*}
where $\displaystyle B_n=\sum_{k=0}^{n}b_k, $ for $n = 0,\cdots,N.$

By the definition of $q_j^n$, we have
\begin{align*}
   q_j^n-q_{j-1}^n=\sum_{k=0}^{N-1}w_k(\rho_{j+k}^n-\rho_{j+k-1}^n). 
\end{align*}
Applying the above Abel's summation by parts formula, we obtain
\begin{align}\label{eq:qdiff_abel}
q_j^n-q_{j-1}^n
&=w_{N-1}(\rho_{j+N-1}^n-\rho_{j-1}^n)+\sum_{k=0}^{N-2}
(w_k-w_{k+1})(\rho_{j+k}^n-\rho_{j-1}^n).
\end{align}
Now, since the weights $w_k$ are non-increasing, the desired
inequalities follow directly from the respective assumptions.
\end{proof}

\begin{lemma}\label{eq:lemaxlemma}
     Assume  that $0<\lambda \le \frac{1}{8}$ and the quadrature weights satisfies \ref{Hyp5} and \eqref{eq:decweights}. If 
     \begin{align}\label{eq:rhobound}
         0\le\rho_{\min}\le \rho_{j+k}^n\le \rho_{\max}\le1 \text{ for } k=-1,\cdots,N
     \end{align}
     then $H$ defined in \eqref{eq:leschemecompact} satisfies 
    \begin{align}
        \rho_{\min}\le H(\rho_{j-1}^{n},\rho_{j}^{n},\cdots,\rho_{j+N}^{n})\le\rho_{\max}.
    \end{align}
\end{lemma}

\begin{proof}
Recall from \eqref{eq:leschemecompact} that
\begin{align*}
    H(\rho_{j-1}^n,\ldots,\rho_{j+N}^n)=\frac{S_{j-1}}2+S_jA_j-S_{j-1}A_{j-1},
\end{align*}
where $S_j=\rho_j^n+\rho_{j+1}^n$ and $A_j=A(q_j^n,q_{j+1}^n)$.
In particular, for every $c\in[0,1]$,
\begin{align*}
    H(c,c,\ldots,c)=c.
\end{align*}
We first show that $H$ is non-decreasing with respect
to $\rho_{j-1}^n$ and $\rho_j^n$. Upon differentiating, we obtain
\begin{align*}
\frac{\partial H}{\partial\rho_{j-1}^n}&=\frac12-A_{j-1}
-\frac{\lambda w_0S_{j-1}a_j}{4D_{j-1}^2},\\
\frac{\partial H}{\partial\rho_j^n}&=\frac12+A_j-A_{j-1}
+\frac{\lambda w_0S_ja_{j+1}}{4D_j^2}-\frac{\lambda S_{j-1}
(w_1a_j+w_0b_{j-1})}{4D_{j-1}^2}.
\end{align*}
Using the bounds in \eqref{wbound}, \eqref{eq:abD}, and
\eqref{eq:bound}, together with \eqref{cond:normalisation}, we obtain
\begin{align}\label{eq:par1}
\frac{\partial H}{\partial\rho_{j-1}^n}
&\ge\frac12-\frac{1}{4(1-\lambda)}
-\frac{2\lambda(1+2\lambda)}
{4(1-\lambda)^2}=\frac{1-5\lambda-2\lambda^2}
{4(1-\lambda)^2}\ge0.
\end{align}
where the last inequality follows from $0<\lambda\le \frac{1}{8}.$
Further, noting that $A_j\ge0$, $\frac{\lambda w_0 S_ja_{j+1}}{4D_{j}^{2}} \ge0$ and
\[
w_1a_j+w_0b_{j-1}\le a_j+b_{j-1}
\le2(1+\lambda),
\]
we have
\begin{align}\label{eq:par2}
\frac{\partial H}{\partial\rho_j^n}
&\ge\frac12-\frac{1}{4(1-\lambda)}
-\frac{4\lambda(1+\lambda)}
{4(1-\lambda)^2}=\frac{1-7\lambda-2\lambda^2}
{4(1-\lambda)^2}\ge0.
\end{align}
Thus $H$ is non-decreasing in its first two
arguments. Now we write 
 \begin{align*}
     H(\rho_{j-1}^{n},\rho_{j}^{n},\cdots,\rho_{j+N}^{n})-\rho_{\min}
     &=\mathcal{T}_1+\mathcal{T}_2,
 \end{align*}
 where 
 \begin{align}
     \mathcal{T}_1&:=H(\rho_{j-1}^{n},\rho_{j}^{n},\rho_{j+1}^{n},\cdots,\rho_{j+N}^{n})-H(\rho_{\min},\rho_{\min},\rho_{j+1}^{n},\cdots,\rho_{j+N}^{n}),\\
     \mathcal{T}_2&:=H(\rho_{\min},\rho_{\min},\rho_{j+1}^{n},\cdots,\rho_{j+N}^{n})-H(\rho_{\min},\rho_{min},\cdots,\rho_{\min}).
 \end{align}
Applying mean value theorem and using \eqref{eq:rhobound}, \eqref{eq:par1} and \eqref{eq:par2}, we obtain $\mathcal{T}_1\ge 0.$ 
Next, using the definition of $H$ \eqref{eq:leschemecompact} in $\mathcal{T}_2$, and adding and subtracting $\rho_{\min}A_j$, we get
\begin{align}\label{lemaxprinc:term2}
    \mathcal{T}_2
    &=2\rho_{\min}(A_j-A_{j-1})+(\rho_{j+1}^{n}-\rho_{\min})A_j.
\end{align}
We observe from Lemma \ref{eq:qlebound1} that $q_j^{n}\ge q_{j-1}^{n}$ and $ \ q_{j+1}^{n}\ge q_j^{n}.$ Consequently, $A_j\ge A_{j-1}$ as $A$ is non-decreasing. Thus, along with \eqref{eq:rhobound}, we deduce $\mathcal{T}_2 \ge 0.$ Hence, it follows that
\begin{align*}
    H(\rho_{j-1}^{n},\rho_{j}^{n},\cdots,\rho_{j+N}^{n})-\rho_{\min}=\mathcal{T}_1+\mathcal{T}_2 \ge 0.
\end{align*}
Analogously, we can show that $ H(\rho_{j-1}^{n},\rho_{j}^{n},\cdots,\rho_{j+N}^{n})\le\rho_{\max}.$ This completes the proof of lemma.
\end{proof}
\begin{theorem}\label{theorem:maxprinciple}
    The numerical solution $\rho^{\eta}_h$ produced by the scheme \eqref{eq:leschemecompact} satisfies 
    \begin{align}\label{eq:maxprinciple}
        \inf_{x\in\mathbb{R}}\rho_0(x)\le\rho^{\eta}_h(t,x)\le \sup_{x\in\mathbb{R}}\rho_0(x), \ (t,x)\in [0,\infty)\times \mathbb{R}.
    \end{align}
\end{theorem}
\begin{proof}
    Proof of this theorem uses the principle of mathematical induction on $n$. For the base case $n=0$, the inequality holds trivially. For the inductive step, we assume that 
    $\displaystyle \inf_{x\in\R}\rho_0(x)\le\rho_j^n\le \sup_{x\in \R}\rho_0(x), \, \forall j \in \mathbb{Z}$ holds for $n\in \N$. Now, applying Lemma \ref{eq:lemaxlemma} with $\rho_{\min}=\inf_{x\in \R}\rho_0(x)$ and $\rho_{\max}=\sup_{x\in \R}\rho_0(x)$ yields
    \begin{align}
       \inf_{x\in \R}\rho_0(x)\le\rho_{j}^{n+1}\le\sup_{x\in\R}\rho_0(x).
   \end{align}
  This completes the proof.
\end{proof}

\section{Monotonicity and TVD}\label{sec:Monotonicity and TVD}
To establish the monotonicity of the scheme
\eqref{eq:leconservativescheme}, we need to show that the
partial derivatives of the update operator $H$,
defined in \eqref{eq:leschemecompact}, with respect
to each of its arguments are non-negative under
suitable assumptions. We begin by computing the
partial derivatives of $A_j$ and $A_{j-1}$. Using the convention that $w_{-2}=w_{-1}=w_N=w_{N+1}=0$, the partial derivatives of $A_j$ and $A_{j-1}$ can be compactly expressed as
\begin{align*}
        \frac{\partial A_j}{\partial \rho_{j+k}^{n}}&=\frac{\lambda(w_k a_{j+1}+w_{k-1}b_{j})}{4 D_j^2},\\ \frac{\partial A_{j-1}}{\partial \rho_{j+k}^{n}}&=\frac{\lambda(w_{k+1} a_{j}+w_{k}b_{j-1})}{4 D_{j-1}^2}.    
\end{align*}

    The partial derivatives of $H$ with respect to each of its argument is computed as:
    \begin{align}
        \frac{\partial H}{\partial \rho_{j-1}^{n}}&=\half-A_{j-1}-\frac{\lambda w_0 S_{j-1} a_{j}}{4D_{j-1}^2}\label{eq:PDj-1}\\
        \frac{\partial H}{\partial \rho_{j}^{n}}
         &=\half+A_{j}-A_{j-1}+\frac{\lambda w_0 S_{j}a_{j+1}}{4D_j^2}-\frac{\lambda
         S_{j-1}(w_1a_j+ w_0 b_{j-1})}{4D_{j-1}^2}\label{eq:PDj}\\
         \frac{\partial H}{\partial \rho_{j+1}^{n}}
         &=A_j+\frac{\lambda S_j(w_1a_{j+1}+w_0b_j)}{4D_j^2}-\frac{\lambda S_{j-1}(w_2a_j+w_1b_{j-1})}{4D_{j-1}^2}\label{eq:PDj+1}\\
         \frac{\partial H}{\partial \rho_{j+k}^n}
         &=\frac{\lambda S_j(a_{j+1}w_k+b_jw_{k-1})}{4 D_j^2}-\frac{\lambda S_{j-1}(w_{k+1}a_j+w_k b_{j-1})}{4 D_{j-1}^2} , \text{ for }k=2,\cdots,N.\label{eq:PDj+k}
    \end{align}

It is not straightforward to establish the non-negativity of all the partial derivatives in \eqref{eq:PDj-1}-\eqref{eq:PDj+k}. Particularly,  an essential ingredient in establishing the non-negativity of the partial derivatives in \eqref{eq:PDj+k} is a one-sided Lipschitz estimate, which we derive in this section. The main result in this direction is stated below.

\begin{theorem}(One-sided Lipschitz estimate)\label{Lemma:onesidedestimate}
    Assume that 
    \begin{align}
         0<\eta\le \eta_0=\frac{c \rho_{\min}}{2w(0)L},
    \end{align}
    where $c$ is a constant as in \eqref{assump:lequad1} and the constants $\rho_{\min}$ and $L$ are defined as in \eqref{assump:leinitial}. Let $\displaystyle \{\rho_j^n\}_{j\in \mathbb{Z}}^{n\ge0}$ be the numerical solution produced by the scheme \eqref{eq:leschemecompact}. Define the discrete differences by
    \begin{align}\label{eq:Lip_est}
        r_j^n=\rho_{j+1}^{n}-\rho_{j}^{n}, \ \ j\in\mathbb{Z}, \ n\ge0.
    \end{align}
    Then the following one-sided estimate holds:
    \begin{align}\label{eq:osest}
        r_j^n\ge -Lh  \ \ j\in\mathbb{Z}, \ n\ge0.
    \end{align}
\end{theorem}
The proof of this theorem relies on a lemma given below.

\begin{lemma}\label{Lemma:convexcombination}
    Let $0<\lambda\le\frac{1}{8}$ and assume that
    \begin{align}\label{etabound}
         0<\eta\le \eta_0=\frac{c \rho_{\min}}{2w(0)L},
    \end{align}
     where $c$ is the constant appearing in \eqref{assump:lequad1}, $\rho_{\min}$ and $L$ are as in  \eqref{assump:leinitial}.
    Define $P_j:=r_{j-1}^n+2r_{j}^n+r_{j+1}^n$ and $r_j^n:=\rho_{j+1}^n-\rho_j^n, \, j\in\mathbb{Z}$. Suppose further that $r_j^n\ge-Lh$   $ \forall j\in \mathbb{Z}$. Then the $r_j^{n+1}$ admits a representation
\begin{align}\label{eq:leconvexcombination}
    r_{j}^{n+1}=\sum_{k=-1}^{N}c_kr_{j+k}^n+\frac{\lambda P_j^2}{8D_{j+1}},
\end{align}
where the coefficients $c_{k}$ satisfies $c_k\ge0$ and $\displaystyle\sum_{k=-1}^{N}c_k=1.$ 
\end{lemma}
\begin{proof}
         It follows from the definition of the scheme \eqref{eq:leschemecompact} that
    \begin{align}\label{eq:scheme-onesided2}
    \rho_{j+1}^{n+1}&=\frac{S_j}{2}+S_{j+1}A_{j+1}-S_{j}A_{j},
    \end{align}
and hence we write
\begin{align}
    r_{j}^{n+1}&=\rho_{j+1}^{n+1}-\rho_j^{n+1} 
    =\frac{r_{j-1}^n+r_{j}^n}{2}+S_{j+1}A_{j+1}-2S_{j}A_j+S_{j-1}A_{j-1}. \label{eq:est1}
\end{align}
By adding and subtracting $S_{j+1}A_j$, $S_{j-1}(A_{j+1}-A_{j})$, and $S_{j-1}A_j$ on the right-hand side of \eqref{eq:est1}, we obtain
\begin{align}\label{eq:est3}
    r_{j}^{n+1}
    &=\frac{r_{j-1}^n+r_{j}^n}{2}+(S_{j+1}-S_{j-1})(A_{j+1}-A_{j})+(S_{j+1}-2S_{j}+S_{j-1})A_{j}+S_{j-1}(A_{j+1}-2A_{j}+A_{j-1}).
\end{align}
Upon substituting the definition of $S$ and simplifying the second and third term on the right-hand side of \eqref{eq:est3}, we get
\begin{align}\label{eq:est4}
    r_{j}^{n+1}&=\frac{r_{j-1}^n+r_{j}^n}{2}+(r_{j+1}^n+2r_{j}^n+r_{j-1}^n)(A_{j+1}-A_{j})+(r_{j+1}^n-r_{j-1}^{n})A_{j}+S_{j-1}(A_{j+1}-2A_{j}+A_{j-1}) \nonumber\\
    &=\left(\half-A_j\right)r_{j-1}^n+\frac{r_j^n}{2}+A_jr_{j+1}^n+(r_{j+1}^n+2r_{j}^n+r_{j-1}^n)(A_{j+1}-A_{j})+S_{j-1}(A_{j+1}-2A_{j}+A_{j-1}).
\end{align}
Next, we simplify the differences $(A_{j+1}-A_{j})$ and $(A_{j+1}-2A_{j}+A_{j-1})$ in \eqref{eq:est4}.  Expanding the term $(A_{j+1}-A_{j})$ using \eqref{eq:A} and \eqref{eq:abD},  and subsequently adding and subtracting $b_jD_j$ in the numerator yields
\begin{align}\label{eq:est5}
    A_{j+1}-A_j
    &=\frac{\lambda(q_{j+1}^n-q_j^n)(2D_j-b_j)+\lambda b_j (q_{j+2}^n-q_{j+1}^n)}{4D_jD_{j+1}}.
\end{align}
Since
\begin{align*}
    2D_j-b_j
    &=1+2\lambda-2\lambda q_{j+1},
\end{align*}
we can write
\begin{align}\label{eq:asumb}
    a_{j+1}+b_j=2D_j, \, \forall j\in\mathbb{Z},
\end{align} 
and hence \eqref{eq:est5} reduces to
\begin{align}\label{eq:est6}
    A_{j+1}-A_j=\frac{\lambda[a_{j+1}(q_{j+1}^n-q_j^n)+b_j (q_{j+2}^n-q_{j+1}^n)]}{4D_jD_{j+1}}.
\end{align}
Further, to simplify $(A_{j+1}-2A_{j}+A_{j-1})$, we add and subtract $b_j(q_{j+1}^n-q_j^n)$ in the numerator of \eqref{eq:est6}. Now, using \eqref{eq:asumb}, we obtain
\begin{align}\label{eq:est7}
    A_{j+1}-A_j
    &=\frac{\lambda(q_{j+1}^n-q_j^n)}{2 D_{j+1}}+\frac{\lambda b_j[(q_{j+2}^n-q_{j+1}^n)-(q_{j+1}^n-q_{j}^n)]}{4D_jD_{j+1}}.
\end{align}

Since \eqref{eq:est6} holds for all $j\in \mathbb{Z}$, replacing $j$ by $j-1$ gives
\begin{align}\label{eq:est9}
    A_{j}-A_{j-1}=\frac{\lambda[a_{j}(q_{j}^n-q_{j-1}^n)+b_{j-1} (q_{j+1}^n-q_{j}^n)]}{4D_{j-1}D_{j}}.
\end{align}
Again, for simplifying the term  $(A_{j+1}-2A_{j}+A_{j-1})$ in \eqref{eq:est4}, we add and subtract $(q_{j+1}^n-q_j^n)a_j$ in the numerator of \eqref{eq:est9} and use \eqref{eq:asumb}, to obtain
\begin{align}\label{eq:est10}
    A_{j}-A_{j-1}
    &=\frac{\lambda(q_{j+1}^n-q_{j}^n)}{2 D_j}+\frac{\lambda a_j[(q_{j}^n-q_{j-1}^n)-(q_{j+1}^n-q_j^n)]}{4D_{j-1}D_j}.
\end{align}
Subtracting \eqref{eq:est10} from \eqref{eq:est7}, we conclude
\begin{align}\label{eq:est11}
    A_{j+1}-2A_{j}+A_{j-1}&=(A_{j+1}-A_j)-(A_{j}-A_{j-1})\nonumber\\
    &=\frac{\lambda(q_{j+1}^n-q_{j}^n)}{2}\left[\frac{D_j-D_{j+1}}{D_jD_{j+1}}\right]\nonumber\\
    &\qquad+\left[\frac{\lambda b_j[(q_{j+2}^n-q_{j+1}^n)-(q_{j+1}^n-q_{j}^n)]}{4D_jD_{j+1}}-\frac{\lambda a_j[(q_{j}^n-q_{j-1}^n)-(q_{j+1}^n-q_j^n)]}{4D_{j-1}D_j}\right].
\end{align}
Hence, substituting \eqref{eq:est6} and \eqref{eq:est11} in \eqref{eq:est4}, we get
\begin{align}\label{eq:est13}
     r_{j}^{n+1} 
     &=\left(\half-A_j\right)r_{j-1}^n+\frac{r_j^n}{2}+A_jr_{j+1}^n+\frac{\lambda(r_{j+1}^n+2r_{j}^n+r_{j-1}^n)}{4D_{j}D_{j+1}}\left[a_{j+1}(q_{j+1}^n-q_j^n)+b_j(q_{j+2}^n-q_{j+1}^n)\right]\nonumber\\&\qquad+\frac{\lambda S_{j-1}}{4}\left(\left[\frac{b_{j+1}[(q_{j+2}^n-q_{j+1}^n)-(q_{j+1}^n-q_j^n)]}{D_jD_{j+1}}+\frac{ a_j[(q_{j+1}^n-q_{j}^n)-(q_{j}^n-q_{j-1}^n)]}{D_{j-1}D_{j}}\right]\right).
\end{align}
Next, using the definition \eqref{eq:quadnonlocal} and the convention $
w_{-2}=w_{-1}=w_N=w_{N+1}=0,$
we simplify the differences $q_{j+1}^n-q_j^n$, $q_{j+2}^n-q_{j+1}^n$, and $q_j^n-q_{j-1}^n$ as follows:
\begin{align}\label{eq:qdiff}
\begin{aligned}
    q_{j+1}^n-q_{j}^n&=\sum_{k=0}^{N-1}w_k(\rho_{j+k+1}^n-\rho_{j+k}^n)=\sum_{k=0}^{N-1}w_kr_{j+k}^n=\sum_{k=-1}^{N}w_kr_{j+k}^n\\
     q_{j+2}^n-q_{j+1}^n&=\sum_{k=0}^{N-1}w_k(\rho_{j+k+2}^n-\rho_{j+k+1}^n)=\sum_{k=0}^{N-1}w_kr_{j+k+1}^n=\sum_{k=1}^{N}w_{k-1}r_{j+k}^n=\sum_{k=-1}^{N}w_{k-1}r_{j+k}^n\\
     q_{j}^n-q_{j-1}^n&=\sum_{k=0}^{N-1}w_k(\rho_{j+k}^n-\rho_{j+k-1}^n)=\sum_{k=0}^{N-1}w_kr_{j+k-1}^n=\sum_{k=-1}^{N-2}w_{k+1}r_{j+k}^n=\sum_{k=-1}^{N}w_{k+1}r_{j+k}^n.
\end{aligned}
\end{align}
Substituting \eqref{eq:qdiff} in \eqref{eq:est13} yields
\begin{align*}
    r_{j}^{n+1} 
    &=\mathcal{R}_1+\mathcal{R}_2+\mathcal{R}_3,
\end{align*}
where 
\begin{align*}
    \mathcal{R}_1&:=\left(\half-A_j\right)r_{j-1}^n+\frac{r_j^n}{2}+A_jr_{j+1}^n,\\
    \mathcal{R}_2&:=\frac{\lambda(r_{j+1}^n+2r_{j}^n+r_{j-1}^n)}{4D_{j}D_{j+1}}\left[\sum_{k=-1}^{N}(a_{j+1}w_k+b_j w_{k-1})r_{j+k}^n)\right],\\
    \mathcal{R}_3&:=\frac{\lambda S_{j-1}}{4}\left[\frac{b_{j+1}\sum_{k=-1}^{N}(w_{k-1}-w_k)r_{j+k}^n}{D_jD_{j+1}}+\frac{a_j\sum_{k=-1}^{N}(w_k-w_{k+1})r_{j+k}^n}{D_{j-1}D_{j}}\right].
\end{align*}
By defining
\begin{align*}
     Q_j:=\sum_{k=-1}^{N}(a_{j+1}w_k+b_jw_{k-1})r_{j+k}^n,
\end{align*}
and writing $P_j$ as
\begin{align*}
    P_j=\sum_{k=-1}^{N}p_kr_{j+k}^n,
\end{align*}
where $p_{-1}=1, \ p_0=2,\ p_1=1$ and $p_k=0$ for $k\ne -1,0,1,$ we obtain 
\begin{align*}
    \mathcal{R}_2=\frac{\lambda P_jQ_j}{4D_jD_{j+1}}.
\end{align*}
Adding and subtracting $\displaystyle\frac{D_j P_j}{2}$ in $Q_j$, we get
\begin{align*}
    P_jQ_j&=\frac{D_j P_j^2}{2}+P_j\left(Q_j-\frac{D_j P_j}{2}\right)\\
    &=\frac{D_j P_j^2}{2}+P_j\sum_{k=-1}^{N}\left(a_{j+1}w_k+b_jw_{k-1}-\frac{D_j p_k}{2}\right)r_{j+k}^n.
\end{align*}
Consequently,
\begin{align*}
     \mathcal{R}_2 = \frac{\lambda P_j^2}{8D_{j+1}}
        + \frac{\lambda P_j}{4D_jD_{j+1}}
          \sum_{k=-1}^{N}\left(a_{j+1}w_k+b_jw_{k-1}-\frac{D_jp_k}{2}\right)r_{j+k}^n.
\end{align*}
Therefore,
\begin{align*}
    r_{j}^{n+1}&=\left(\half-A_j\right)r_{j-1}^n+\frac{r_j^n}{2}+A_jr_{j+1}^n+\frac{\lambda P_j}{4D_{j}D_{j+1}}\sum_{k=-1}^{N}\left(a_{j+1}w_k+b_jw_{k-1}-\frac{D_j p_k}{2}\right)r_{j+k}^n\\&\qquad+\frac{\lambda D_j P_j^2}{8D_jD_{j+1}}+\frac{\lambda S_{j-1}}{4}\left[\frac{b_{j+1}\displaystyle\sum_{k=-1}^{N}(w_{k-1}-w_k)r_{j+k}^n}{D_jD_{j+1}}+\frac{a_j\displaystyle\sum_{k=-1}^{N}(w_k-w_{k+1})r_{j+k}^n}{D_{j-1}D_{j}}\right].
\end{align*}
Thus,
\begin{align}
    r_{j}^{n+1}=\sum_{k=-1}^{N}c_kr_{j+k}^n+\frac{\lambda D_jP_j^2}{8\Dj}=\sum_{k=-1}^{N}c_kr_{j+k}^n+\frac{\lambda P_j^2}{8D_{j+1}},
\end{align}
where the coefficients $c_{k}$ are given by
\begin{align*}
     c_{-1}&=\half -A_j -\frac{\lambda P_j}{8 D_{j+1}}-\frac{\lambda w_0a_j S_{j-1}}{4D_{j-1}D_j},\\
     c_{0}&=\half+\frac{\lambda P_j(a_{j+1}w_0-D_j)}{4D_{j}D_{j+1}} -\frac{\lambda w_0 S_{j-1} b_{j+1}}{4D_jD_{j+1}}+\frac{\lambda S_{j-1} a_{j}(w_0 -w_1)}{4D_{j-1}D_j},\\
     c_1&= A_j+\frac{\lambda P_j(a_{j+1}w_1+b_j w_0-\frac{D_j}{2})}{4D_jD_{j+1}}+\frac{\lambda S_{j-1}b_{j+1}(w_0-w_1)}{4D_jD_{j+1}}+\frac{\lambda S_{j-1}a_j(w_1-w_2)}{4D_{j-1}D_j},\\
     c_k&=\frac{\lambda P_j(a_{j+1}w_k+b_jw_{k-1})}{4D_jD_{j+1}}+\frac{\lambda S_{j-1}b_{j+1}(w_{k-1}-w_k)}{4 D_j D_{j+1}}+\frac{\lambda S_{j-1}a_j(w_k-w_{k+1})}{4D_{j-1}D_j},  \text{ for } k=2,\cdots,N.
\end{align*}
We have $\displaystyle\sum_{k=-1}^{N}c_k=1$ as required. It remains to show that all the coefficients $c_k$ are non-negative. From the definition of $P_j$ and the discrete differences, we have, for $0<\rho_j^n\le 1, \forall j\in\mathbb{Z},$
    \begin{align*}
        |P_j|\le|\rho_{j+1}^n-\rho_{j}^n|+|\rho_{j+2}^n-\rho_{j-1}^n|\le 2.
    \end{align*}
    On the other hand the assumption $r_j^n\ge-Lh$ yields 
    \begin{align}\label{eq:Plbound}
        P_j\ge -4Lh.
    \end{align}
     Consequently,
    \begin{align}\label{eq:Pbound}
        -4Lh\le P_j\le2.
    \end{align}
Using \eqref{assump:lequad1}, \eqref{wbound}, \eqref{eq:decweights}, \eqref{eq:abD}, \eqref{eq:bound} and \eqref{eq:Pbound}, together with  $0<\lambda\le \frac{1}{8}$, we obtain
\begin{align}\label{eq:cbounds}
\begin{aligned}
    c_{-1}&\ge \half -\frac{1}{4(1-\lambda)}-\frac{\lambda}{4(1-\lambda)}-\frac{2\lambda(1+2\lambda)}{4(1-\lambda)^2}=\frac{1-6\lambda-\lambda^2}{4(1-\lambda)^2}\ge0\\
    c_{0}&\ge \half -\frac{2\lambda}{4(1-\lambda)^2}-\frac{2\lambda(1+2\lambda)}{4(1-\lambda)^2}-\frac{2\lambda}{4(1-\lambda)}\ge\frac{2-10\lambda}{4(1-\lambda)^2}\ge0\\
     c_{1}&\ge \frac{1-2\lambda}{4(1+\lambda)}-\frac{2\lambda(1+2\lambda)}{4(1-\lambda)^2}-\frac{\lambda}{4(1-\lambda)}\ge \frac{1-7\lambda-\lambda^2-5\lambda^3}{4(1+\lambda)(1-\lambda)^2}\ge 0
     \end{aligned}
\end{align}
It remains to consider $c_k$ for $k=2,\ldots,N$. Using \eqref{assump:lequad1}, \eqref{eq:abD}, and \eqref{eq:bound}, we obtain a lower bound for the first two terms in the expression for $c_k$:
\begin{align*}
    c_k\ge\frac{\lambda \rho_{\min}c(\frac{h}{\eta})^2(1-\lambda)}{(1+\lambda)^2}+\frac{\lambda S_{j-1}a_j(w_k-w_{k+1})}{4D_{j-1}D_j}.
\end{align*}

Since the weights are non-increasing and using \eqref{eq:asumb}, along with \eqref{assump:lequad1} , we have $\displaystyle 0\le a_{j+1}w_k+b_{j}w_{k-1}\le 2D_jw(0)\frac{h}{\eta}$. Further, using \eqref{eq:Plbound} gives 
\begin{align*}
    c_k\ge \lambda\frac{h^2}{\eta}\left[\frac{c\rho_{\min}(1-\lambda)}{\eta(1+\lambda)^2}-\frac{2w(0)L}{(1-\lambda)}\right]\ge 0
\end{align*}
where the last inequality follows from \eqref{etabound}. This completes the proof.
\end{proof}

 Proof of Theorem \ref{Lemma:onesidedestimate}: We proceed by induction on $n$. For the base case $n=0$, the estimate follows directly from \eqref{assump:leinitial}. Assume now that the inequality 
 \begin{align*}
     r_j^n\ge-Lh ,
 \end{align*}
 holds for some $n\in\mathbb{N}.$ By Lemma \ref{Lemma:convexcombination} we have,
 \begin{align*}
      r_{j}^{n+1}=\sum_{k=-1}^{N}c_kr_{j+k}^n+\frac{\lambda P_j^2}{8D_{j+1}},
 \end{align*}
 where the second term is non-negative and $c_k\ge0$, $\sum_{k=-1}^{N}c_k=1.$ Therefore
 \begin{align*}
     r_j^{n+1}\ge -Lh.
 \end{align*} 
 This completes the proof.
 
Now we state the monotonicity result in the following theorem.
\begin{theorem}
    Assume that the hypotheses \ref{Hyp1}-\ref{Hyp5} hold and 
    \begin{align}
        0<\eta\le \eta_0=\frac{c \rho_{\min}}{2w(0)L},
    \end{align}
    where $c$ is the constant as in \eqref{assump:lequad1},   $\rho_{\min}$ and $L$ are the constants as in \eqref{assump:leinitial}. Then  the numerical scheme is monotone provided $0<\lambda\le\frac{1}{8}$.  Equivalently, $H$ defined in \eqref{eq:leschemecompact} is non-decreasing in each of its arguments.
\end{theorem}
\begin{proof}
Using the bounds \eqref{wbound}, \eqref{eq:abD} and \eqref{eq:bound}, together with the assumption $0<\lambda\le \frac{1}{8}$, we obtain
\begin{align*}
     \frac{\partial H}{\partial \rho_{j-1}^n}&\ge \half -\frac{1}{4(1-\lambda)}-\frac{2\lambda(1+2\lambda)}{4(1-\lambda)^2}
      =\frac{1-5\lambda-2\lambda^2}{4(1-\lambda)^2}\ge 0.
\end{align*}
Similarly, applying the same bounds in \eqref{eq:PDj} and \eqref{eq:PDj+1} we obtain
\begin{align*}
     \frac{\partial H}{\partial \rho_{j}^n}&\ge \half+ \frac{1-2\lambda}{4(1+\lambda)}-\frac{1}{4(1-\lambda)}-\frac{4\lambda(1+\lambda)}{4(1-\lambda)^2}
           =\frac{2-10\lambda-4\lambda^2-4\lambda^3}{4(1+\lambda)(1-\lambda)^2}\ge 0,\\
            \frac{\partial H}{\partial \rho_{j+1}^n}&\ge A_{j}-\frac{\lambda S_{j-1}}{2 D_{j-1}}\ge\frac{1-2\lambda}{4(1+\lambda)}-\frac{2\lambda}{2(1-\lambda)}
        =\frac{1-7\lambda-2\lambda^2}{4(1-\lambda^2)}\ge 0.
\end{align*}
It remains to consider the case for $k=2,\cdots,N.$ Starting from \eqref{eq:PDj+k}, adding and subtracting the terms $\frac{\lambda S_j w_{k}b_j}{4D_j^2} $ and $ \frac{\lambda S_{j-1}w_{k}a_j}{4D_{j-1}^2},$ we write the partial derivatives as
    \begin{align*}    
        \frac{\partial H}{\partial \rho_{j+k}^n} 
          &= T_1+T_2+T_3,
    \end{align*}
    where
    \begin{align*}
        T_1&:= \frac{\lambda S_{j-1}(w_k-w_{k+1})a_j}{4D_{j-1}^2}, \ T_2:=\frac{\lambda w_{k}}{2}\left[\frac{S_{j}}{D_j}-\frac{ S_{j-1}}{D_{j-1}} \right], \mbox{ and } T_3:=\frac{\lambda S_j (w_{k-1}-w_{k})b_j}{4D_j^2}.
    \end{align*}
    Now, writing  $T_2$ as 
    \begin{align*}
       T_2&=\frac{\lambda w_{k}}{2}\bigg[\frac{S_{j}D_{j-1}-S_{j-1}D_j}{D_{j-1}D_{j}}\bigg].
    \end{align*}
    and subsequently  adding and subtracting $S_{j-1}D_{j-1}$ in the numerator, we write 
    \begin{align*}
       S_{j}D_{j-1}-S_{j-1}D_j = (S_j-S_{j-1})D_{j-1}+S_{j-1}(D_{j-1}-D_{j}).
    \end{align*}
Hence, using the definitions in \eqref{eq:abD}, together with \eqref{eq:qdiff}, the term $T_2$ can be expressed as 
   \begin{align*}
       T_2 =\frac{\lambda w_k}{2D_{j-1}D_j}\left[(D_{j-1}-\lambda w_{0}S_{j-1})r_{j-1}^{n}+r_{j}^{n}D_{j-1}+\sum_{k=1}^{N}\lambda S_{j-1}(w_{k-1}-w_{k})r_{j+k-1}^{n}\right].
    \end{align*}
Using \eqref{wbound}, \eqref{eq:decweights}, \eqref{eq:abD}, and \eqref{eq:bound}, together with $0<\lambda\le \frac18$, we observe that all the coefficients of $r_{j+\ell}^n,$ for $\ell=-1,\ldots,N-1,$ in the above expression are non-negative. Moreover, the sum of these coefficients is $2D_{j-1}.$ Using these observations, together with \eqref{assump:lequad1} and the one-sided estimate \eqref{eq:osest}, we obtain
    \begin{align*}
      T_1&\ge \frac{2\lambda\rho_{\min}c\left(\frac{h}{\eta}\right)^2}{4(1+\lambda)^2},\ 
      T_{2}\ge-\frac{\lambda Lh^2w(0)}{\eta (1-\lambda)},\mbox{ and }
      T_{3}\ge \frac{2\lambda\rho_{\min}c\left(\frac{h}{\eta}\right)^2(1-2\lambda)}{4(1+\lambda)^2}.
  \end{align*}
  Adding these bounds yields
  \begin{align*}
      \frac{\partial H}{\partial \rho_{j+k}}&\ge \frac{\lambda h^2}{\eta}\left[\frac{c\rho_{\min}(1-\lambda)}{\eta (1+\lambda)^2}-\frac{ Lw(0)}{(1-\lambda)}\right]\ge 0,
  \end{align*}
  where the last inequality follows from \eqref{etabound}. This completes the proof.
\end{proof}
A direct consequence of the monotonicity of the scheme is its total variation diminishing property, which is stated in the following theorem.
\begin{theorem}[Total variation diminishing property]\label{thm:TVD}
Assume Hypotheses \ref{Hyp1}--\ref{Hyp5}. Let $c$ be the constant in
\eqref{assump:lequad1}, and let $\rho_{\min}$ and $L$ be as in
\eqref{assump:leinitial}. Suppose that
\[
0<\lambda\le\frac18,
\qquad
0<\eta\le\eta_0:=\frac{c\rho_{\min}}{2w(0)L}.
\]
Then the numerical solution
generated by \eqref{eq:leschemecompact} satisfies, for every $n\ge0$,
\begin{align}\label{TVDprop}
    \sum_{j\in\mathbb Z}|\rho_{j+1}^n-\rho_j^n|
\le\sum_{j\in\mathbb Z}|\rho_{j+1}^0-\rho_j^0|
\le\mathrm{TV}(\rho_0).
\end{align}
\end{theorem}
\begin{proof}
    The proof follows the standard argument for monotone schemes for scalar conservation laws; see \cite{godlewski1991hyperbolic} (Theorem 3.2, p. 126). 
\end{proof}
\section{Asymptotic convergence}\label{sec:Asym.Conv.}
In this section, we prove the main convergence result of the paper. The proof relies on several auxiliary estimates. To begin with, we first derive a temporal total variation bound for the numerical solution. Further, we obtain a sharp entropy estimate for the convergence to the entropy solution of the corresponding local conservation law. These estimates, together with the spatial bounds established in the previous sections, form the key ingredients in the proof of the main Theorem \ref{mainthm}. We begin by deriving the required time estimate in the following lemma.
\begin{lemma}\label{Lemma:Letimeestimate}
 If $\rho_j^{n+1}$ is constructed using the scheme \eqref{eq:leschemecompact} and for $0<\lambda\le \frac{1}{8}$, the following estimate holds
    \begin{align*}
        \sum_{j\in\mathbb{Z}}|\rho_{j}^{n+1}-\rho_j^n|\le \mathrm{TV}(\rho_0).
    \end{align*}
\end{lemma}
\begin{proof}
    Using the scheme \eqref{eq:leschemecompact}, we write 
    \begin{align}\label{eq:timeest1}
         \rho_{j}^{n+1}-\rho_j^n
         &=\frac{-r_{j-1}^n}{2}+S_jA_j-S_{j-1}A_{j-1}.
    \end{align}
    By adding and subtracting $S_{j}A_{j-1}$ in the right-hand side of \eqref{eq:timeest1}, we obtain
    \begin{align*}
        \rho_{j}^{n+1}-\rho_j^n
        &=(A_{j-1}-\half)r_{j-1}^{n}+r_j^nA_{j-1}+S_{j}(A_j-A_{j-1}).
    \end{align*}
    Further using \eqref{eq:abD}, \eqref{eq:bound} and \eqref{eq:est9}, we get
    \begin{align*}
        |\rho_j^{n+1}-\rho_j^n|&\le \left|A_{j-1}-\half\right||r_{j-1}^n|+|r_j^n|A_{j-1}+|S_j||A_j-A_{j-1}|\\
        &\le \left(\half-\frac{1-2\lambda}{4(1+\lambda)}\right)|r_{j-1}^n|+\frac{ r_j^n}{4(1-\lambda)}+2\lambda\frac{|q_j^n-q_{j-1}^n|(1+2\lambda)+|q_{j+1}^n-q_j^n|}{4(1-\lambda)^2}
    \end{align*}
    Taking summation over $j \in \mathbb{Z}$ on both sides, and using 
    \begin{align}
    \begin{aligned}\label{eq:Tvdef}
        \sum_{j\in \mathbb{Z}}r_j^n&=\sum_{j\in \mathbb{Z}}|\rho_{j+1}^n-\rho_j^n|=\mathrm{TV}(\rho^n),\\
        \sum_{j\in \mathbb{Z}}|q_j^n-q_{j-1}^n|&=\sum_{j\in \mathbb{Z}}\left|\sum_{k=0}^{N-1}w_{k}(\rho_{j+k}^n-\rho_{j+k-1}^n)\right|\le \sum_{k=0}^{N-1}w_k\sum_{j\in \mathbb{Z}}|\rho_{j+k}^n-\rho_{j+k-1}^n|=\mathrm{TV}(\rho^n),
    \end{aligned}
    \end{align}
    together with Theorem ~\ref{thm:TVD}, we get
    \begin{align*}
          \sum_{j\in \mathbb{Z}}|\rho_j^{n+1}-\rho_j^n|&\le  \left[\left(\half-\frac{1-2\lambda}{4(1+\lambda)}\right)+\frac{ 1}{4(1-\lambda)}+\frac{\lambda(1+\lambda)}{(1-\lambda)^2}\right]\mathrm{TV}(\rho_0)\le \,\mathrm{TV}(\rho_0)
    \end{align*}
    where the last inequality holds for $\displaystyle 0<\lambda\le \frac{1}{8}$.
\end{proof}
Next, we obtain a sharper version of the estimate \eqref{eq:osest}, which is crucial in establishing that the numerical scheme \eqref{eq:leschemecompact} satisfies the entropy condition \eqref{eq:leentropy} in the asymptotic limit. Denote $$\displaystyle L^n:=\sup_{j\in\mathbb{Z}}\max\left\{\frac{-r_j^n}{h},0\right\},$$ for $\ n\ge0,$ where $r_j^n$ is defined as in Lemma \ref{Lemma:onesidedestimate}. Now, from Theorem \ref{Lemma:onesidedestimate}, it follows that \begin{align}\label{eq:sharp_bd_a}
    L^n \leq L < \infty, \ \ j\in\mathbb{Z}, \ n\ge0,
\end{align}where $L$ is defined as in \eqref{assump:leinitial}. In the following Lemma, we establish that an improved upper bound that decreases with increasing $n,$ can be obtained  for the term $L^n.$
\begin{lemma}\label{Lemma:lesharperestimate}
 Assume that 
    \begin{align}
        0<\eta\le \eta_0=\frac{c \rho_{\min}}{2w(0)L},
    \end{align}
    where $c$ is a constant as in \eqref{assump:lequad1} and the constants $\rho_{\min}$ and $L$ are defined as in \eqref{assump:leinitial}. Further, let $h$ be small enough so that $0<Lh\le\frac{1}{8}.$ Then,  we have
    \begin{align}\label{eq:sharpest}
     L^n\le \frac{1}{\frac{1}{L^0}+2n\Delta t}\le\frac{1}{2n\Delta t}.
\end{align}

\end{lemma}
\begin{proof}
 Using the one-sided estimate \eqref{eq:osest} for the term $D_{j+1}$ in \eqref{eq:leconvexcombination} we get,
\begin{align*}
    D_{j+1}&\le 1+\lambda Lh.
\end{align*}
Hence, 
\begin{align*}
    \frac{\lambda P^2}{8D_{j+1}}\ge \frac{\lambda P^2}{8(1+\lambda Lh)}.
\end{align*}
Therefore
\begin{align}\label{eq:leconvexsimplified}
    r_{j}^{n+1}&\ge \sum_{k=-1}^{N}c_kr_{j+k}^n+\frac{\lambda P^2}{8(1+\lambda Lh)}
    =c_{-1}r_{j-1}^n+c_0r_j^n+c_1r_{j+1}^n+\frac{\lambda P^2}{8(1+\lambda Lh)}+\sum_{k=2}^{N}c_kr_{j+k}^n.
\end{align}
Define function $f$ as
\begin{align}
    f(r_{j-1}^{n},r_j^{n},r_{j+1}^{n}):=c_{-1}r_{j-1}^{n}+c_0r_j^{n}+c_1r_{j+1}^{n}+\frac{\lambda P^2}{8(1+\lambda Lh)}.
\end{align}
By Lemma \ref{lemma:fnondecreasing}, the function $f$ is non-decreasing in each of its arguments and using one-sided estimate \eqref{eq:osest} together with \eqref{eq:sharp_bd_a}, we get $$f(r_{j-1}^n,r_{j}^n,r_{j+1}^n)\ge f(-L^nh,-L^nh,-L^nh),$$ where
\begin{align*}
    f(-L^nh,-L^nh,-L^nh)
    &=-L^nh(c_{-1}+c_0+c_1)+\frac{2\lambda (L^nh)^2}{(1+\lambda L^nh)}.
\end{align*}
Thus \eqref{eq:leconvexsimplified} becomes
\begin{align*}
    r_{j}^{n+1}&\ge -L^nh(c_{-1}+c_0+c_1)+\frac{2\lambda (L^nh)^2}{(1+\lambda L^nh)}+\sum_{k=2}^{N}c_kr_{j+k}^n\\
    &\ge-L^nh(\sum_{k=-1}^{N}c_k)+\frac{2\lambda (L^nh)^2}{(1+\lambda L^nh)}\\
    \frac{ r_{j}^{n+1}}{h}&\ge-L^n+\frac{2\lambda (L^n)^2h}{(1+\lambda L^nh)}\\
     -\frac{ r_{j}^{n+1}}{h}&\le L^n-\frac{2\lambda (L^n)^2h}{(1+\lambda L^nh)}.
\end{align*}
Now we have $\displaystyle L^{n+1}=\sup_j \max\left\{\frac{-r_{j}^{n+1}}{h},0\right\}$, hence we get
\begin{align*}
    L^{n+1}&\le L^n\left(\frac{1-\Delta tL^n}{1+\Delta tL^n}\right).
\end{align*}
Therefore
\begin{align*}
    \frac{1}{L^{n+1}}&\ge \frac{1}{L^n}\left(\frac{1+\Delta tL^n}{1-\Delta tL^n}\right).
\end{align*}
Simplifying it further yields
\begin{align*}
    \frac{1}{L^{n+1}}-\frac{1}{L^{n}}&\ge \frac{1}{L^n}\left(\frac{2\Delta tL^n}{1-\Delta t L^n}\right)=\frac{2\Delta t}{1-\Delta tL^n}\ge 2\Delta t
\end{align*}
where the last inequality comes from the fact that $\Delta t\ge0$ and $L^n\ge 0$, which implies that $1-\Delta tL^n \le 1$. Furthermore, since $\Delta t=\lambda h$, we have $\Delta tL^n=\frac{\lambda}{8}<1.$ Therefore $1-\Delta t L^n>0.$
Using this recursively yields,
\begin{align*}
    \frac{1}{L^{n}}-\frac{1}{L^0}&\ge 2n\Delta t,
\end{align*}
which implies
\begin{align*}
    L^n\le \frac{1}{\frac{1}{L^0}+2n\Delta t}.
\end{align*}
Since $L^0\le L$, we have $\frac{1}{L^0}+2n\Delta t>2n\Delta t$. Hence we get 
\begin{align*}
    L^n\le\frac{1}{\frac{1}{L^0}+2n\Delta t}\le \frac{1}{2n\Delta t}
\end{align*}
This completes the proof.
\end{proof}
We now prove the main convergence result of the paper.
\begin{theorem}\label{mainthm}
    Assume the hypotheses \ref{Hyp1}-\ref{Hyp5} hold and 
    \begin{align}
        0<\eta\le \eta_0=\frac{c \rho_{\min}}{2w(0)L},
    \end{align}
    where $c$ is the constant as in \eqref{assump:lequad1},   $\rho_{\min}$ and $L$ are the constants as in \eqref{assump:leinitial}. When $\eta\rightarrow 0$ and $h\rightarrow 0$ simultaneously, the numerical solution $\rho^{\eta}_h$ produced by the scheme \eqref{eq:leschemecompact} converges in $\mathrm{L}^{1}_{\text{loc}}([0,\infty)\times \mathbb{R})$ to the weak entropy solution of the local model \eqref{eq:leentropy}.
\end{theorem}
\begin{proof}
Recall that 
\begin{align*}
\rho^{\eta}_h(t,x)
=
\sum_{j\in\mathbb{Z}}\sum_{n=0}^{\infty}
\rho_j^n\,\mathbf{1}_{C_j\times\tau^n}(t,x),  
\end{align*}
Let $T>0$ and $R>0$ be fixed, and consider the compact set $K=(0,T)\times (-R,R)$. Further let $N_T=\lfloor\frac{T}{\Delta t}\rfloor.$ The following estimate holds:
\begin{align*}
    \|\rho^{\eta}_h\|_{BV(K)}\le 2TR + \left(2T+\frac{T C}{\lambda}\right)TV(\rho_0) <\infty.
\end{align*}
Hence, the family of numerical solutions $\rho^{\eta}_h$ is uniformly bounded in $\mathrm{BV}_{\text{loc}}([0,\infty)\times \mathbb{R})$. By the consequence of Helly's theorem \cite{EymardGallouetHerbin}, there exists a subsequence $\{\rho^{\eta_l}_{h_l}\}$ which converges in $\mathrm{L}^1_{\text{loc}}([0,\infty)\times \mathbb{R})$ to a limit function $\rho^*$ as $\eta_l \rightarrow 0, h_l \rightarrow 0$ simultaneously. We show that $\rho^*$ satisfies the weak form \eqref{eq:localweaksolution} and the entropy condition \eqref{eq:leentropy}.
Let $\phi \in C_c^1([0,\infty)\times \mathbb{R})$ with $\text{supp} \, \phi \subset [0,T]\times [-R,R]$ and $N_T=[\frac{T}{\Delta t}]$. Denote $\phi_j^n=\phi(t^n,x_j)$ for all $j\in \mathbb{Z}$ and $n\ge0$. Multiplying the scheme \eqref{eq:leconservativescheme} by $h\phi_{j}^{n}$, summing over all $j\in \mathbb{Z}$ and $n\ge0$, and subsequently applying summation by parts yields 
\begin{align*}
    \mathcal{A}_1+ \mathcal{A}_2+ \mathcal{A}_3=0,
\end{align*}
where
\begin{align*}
     \mathcal{A}_1=h\Delta t \sum_{n\ge1}\sum_{j\in\mathbb{Z}}\frac{\phi_j^n-\phi_{j}^{n-1}}{\Delta t}\rho_{j}^n,\ \mathcal{A}_2=h \Delta t\sum_{n\ge0}\sum_{j\in\mathbb{Z}}\frac{\phi_{j+1}^n-\phi_{j}^{n}}{h}F_{j+\half}^n, \, \mbox{ and } \mathcal{A}_3=h\sum_{j\in\mathbb{Z}}\phi_j^0\rho_j^0.
\end{align*}
The terms $\mathcal{A}_1$ and $\mathcal{A}_2$ can be written as 
\begin{align*}
\mathcal{A}_1&=\int_0^{\infty}\int_{\mathbb{R}}\partial_t\phi(t^n,x_j)\rho^{\eta}_h\,dx\,dt\,,\\\mathcal{A}_3&=\int_\mathbb{R}\phi(0,x_j)\rho^{\eta}_h(0,x)\,dx.
\end{align*}
Using dominated convergence theorem we get, 
\begin{align}\label{leconvergence:term13}
    \mathcal{A}_1 \rightarrow \int_0^{\infty}\int_{\mathbb{R}}\partial_t\phi(t,x)\rho^*(t,x)\,dx\,dt, \qquad \mathcal{A}_3 \rightarrow \int_\mathbb{R}\phi(0,x)\rho_0(x)\,dx.
\end{align}
By Adding and subtracting $\rho_j^nv(\rho_j^n)$, we rewrite the term $\mathcal{A}_2$ as
\begin{align*}
    \mathcal{A}_2&=h \Delta t\sum_{n\ge0}\sum_{j\in\mathbb{Z}}\frac{\phi_{j+1}^n-\phi_{j}^{n}}{h}(F_{j+\frac{1}{2}}^n-\rho_j^nv(\rho_j^n))+h \Delta t\sum_{n\ge0}\sum_{j\in\mathbb{Z}}\frac{\phi_{j+1}^n-\phi_{j}^{n}}{h}\rho_{j}^nv(\rho_{j}^n)\\
    &=\mathcal{A}_2^a+\mathcal{A}_2^b.
\end{align*}
The term $\mathcal{A}_2^b$ can be written as 
\begin{align*}
    \mathcal{A}_2^b=\int_{0}^{\infty}\int_{\mathbb{R}}\partial_x\phi(t^n,x_j)\rho(t^n,x_j)v(\rho(t^n,x_j))\,dx\,dt.
\end{align*}
Since $\rho \mapsto \rho v(\rho) $ is Lipschitz on [0,1], we have $\rho^{\eta_l,h_l}v(\rho^{\eta_l,h_l})\rightarrow \rho^*v(\rho^*)$ in $\mathrm{L}^1_{\text{loc}}$ and using dominated convergence theorem we get,
\begin{align*}
    \mathcal{A}_2^b\rightarrow \int_{0}^{\infty}\int_{\mathbb{R}}\partial_x\phi(t,x)\rho^*(t,x)v(\rho^*(t,x))\,dx\,dt.
\end{align*}
We next estimate the term $\mathcal{A}_2^a$. Taking its absolute value we obtain,
\begin{align*}
   |\mathcal{A}_{2}^a|&\le \|\partial_x\phi\|\,\Delta t\sum_{n\le N_T}h\sum_{j \in \mathbb{Z}}|F_{j+\half}^n-\rho_j^nv(q_j^n)+\rho_j^nv(q_j^n)-\rho_j^nv(\rho_j^n)|\\
   &\le\|\partial_x\phi\|\Delta t\sum_{n\le N_T}h\sum_{j \in \mathbb{Z}}|F_{j+\half}^n-\rho_j^nv(q_j^n)|+\|\partial_x\phi\|\,\Delta t\sum_{n\le N_T}h\sum_{j \in \mathbb{Z}}|\rho_j^nv(q_j^n)-\rho_j^nv(\rho_j^n)|
\end{align*}
To establish the desired result, we use the following key estimates: Using the definition of the numerical flux \eqref{eq:lesimplifiedflux}, we obtain
\begin{align*}
    h\sum_{j\in \mathbb{Z}}|F_{j+\half}^{n}-\rho_{j}^nv(q_j^n)|
    &=\frac{h}{\lambda}\sum_{j\in\mathbb{Z}}|2\rho_j^nA(q_j^n,q_j^n)-(\rho_j^n+\rho_{j+1}^n)A(q_j^n,q_{j+1}^n)|.
\end{align*}
Adding and subtracting $2\rho_j^nA(q_j^n,q_{j+1}^n)$ inside the absolute value and using \eqref{eq:A}, we obtain
\begin{align*}
    h\sum_{j\in \mathbb{Z}}|F_{j+\half}^{n}-\rho_j^nv(q_j^n)|
    &=\frac{h}{\lambda}\sum_{j\in\mathbb{Z}}\left|\frac{\rho_j^n(1-2\lambda+2\lambda q_{j}^n)\lambda(q_{j}^n-q_{j+1}^n)}{2(1+\lambda(q_j^n-q_{j+1}^n))}-r_j^nA(q_j^n,q_{j+1}^n)\right|\\
    &\le  h\sum_{j\in \mathbb{Z}}\left|\frac{\rho_j^n(1-2\lambda+2\lambda q_{j}^n)(q_{j}^n-q_{j+1}^n)}{2(1+\lambda(q_j^n-q_{j+1}^n))}\right|+\frac{h}{\lambda}\sum_{j\in\mathbb{Z}}\left|r_j^nA(q_j^n,q_{j+1}^n)\right|
    \end{align*}
    Using \eqref{eq:qdiff} and \eqref{eq:bound}, together with \eqref{eq:Tvdef} and \eqref{TVDprop}, we obtain,
\begin{align}\label{leconvergence:estimate1}
    h\sum_{j\in \mathbb{Z}}|F_{j+\half}^{n}-\rho_jv(q_j^n)|\le \frac{(1+2\lambda)h\mathrm{TV}(\rho_0)}{4\lambda(1-\lambda)}=C_1h\mathrm{TV}(\rho_0)
\end{align}
where $\displaystyle C_1=\frac{1+2\lambda}{4\lambda (1-\lambda)}$. Next we estimate,
\begin{align*}
    h\sum_{j\in\mathbb{Z}}|\rho_j^nv(q_j^n)-\rho_j^nv(\rho_j^n)|&=h\sum_{j\in\mathbb{Z}}|\rho_j^n(\rho_j^n-q_j^n)|\le  h\sum_{j\in\mathbb{Z}}|q_j^n-\rho_j^n|.
\end{align*}
Further using \eqref{eq:quadnonlocal} and \eqref{cond:normalisation} yields,
\begin{align*}
    h\sum_{j\in\mathbb{Z}}|q_j^n-\rho_j^n|&= h\sum_{j\in\mathbb{Z}}\left|\sum_{k=0}^{N-1}w_k\rho_{j+k}^n-\sum_{k=0}^{N-1}w_k\rho_{j}^n\right|\le h\sum_{j\in\mathbb{Z}}\sum_{k=0}^{N-1}w_k|\rho_{j+k}^n-\rho_j^n|
\end{align*}
Further upon using \eqref{eq:Tvdef} and \eqref{assump:lequad1}, together with \eqref{TVDprop} we obtain,
\begin{align}\label{leconvergence:estimate2}
    h\sum_{j\in\mathbb{Z}}|\rho_j^nv(q_j^n)-\rho_j^nv(\rho_j^n)|\le \frac{\eta }{2}w(0)\mathrm{TV}(\rho_0)
\end{align}
Using the estimates \eqref{leconvergence:estimate1} and \eqref{leconvergence:estimate2}, we get the following bound on $T_2^a$:
\begin{align*}
   T_{2}^a
   &\le \|\partial_x\phi\| \Delta t\sum_{n\le N_T}\frac{1+2\lambda}{2\lambda(1-\lambda)}h \mathrm{TV}(\rho_0)+\|\partial_x\phi\|\Delta t \sum_{n\le N_T}\half w(0)\eta \mathrm{TV}(\rho_0) \\
   &\le \|\partial_x\phi\| T \, \mathrm{TV}(\rho_0)\left[C_1h+\half w(0)\eta\right]\rightarrow 0 , \text{ as }h,\eta \rightarrow 0 \, .
\end{align*}
Hence we have
\begin{align}\label{leconvergence:term2}
    T_2\rightarrow \int_{0}^{\infty}\int_{\mathbb{R}}\partial_x\phi(t,x)\rho^*(t,x)v(\rho^*(t,x))\,dx\,dt.
\end{align}
collecting \eqref{leconvergence:term13} and \eqref{leconvergence:term2}, gives the desired weak form \eqref{eq:localweaksolution}. For entropy convergence, consider the numerical solution $\tilde \rho^{\eta}_h$ constructed from linear interpolation. We define linear interpolation in $x$ of the numerical solution as
\begin{align*}
\tilde \rho^{\eta}_h(t,x)=\rho_j^n+\frac{\rho_{j+1}^{n}-\rho_j^n}{h}(x-x_j)=\rho_j^n+\frac{r_j^n}{h}(x-x_j), \ x\in[x_j,x_{j+1}],  \ \text{for } t\in (t^{n-1},t^n].
\end{align*}
Fix $t> 0$, let $n\ge1$ be such that $t\in (t^{n-1},t^n]$ and $x\ne y$ in particular $x<y$. We have \begin{align*}
    \partial_x\tilde\rho^{\eta}_h(t,s)=\frac{r_{j}^{n}}{h}\ge -L^n, \ \text{ for } s\in (x_j,x_{j+1}),
\end{align*}
where above inequality follows from the one-sided estimate \eqref{eq:osest} for $n\ge1$, and $ \displaystyle L^n=\sup_j\max\left\{\frac{-r_j^n}{h},0\right\}$. Hence, we obtain
\begin{align*}
    \tilde \rho^{\eta}_h(t,y)-\tilde \rho^{\eta}_h(t,x)&=\int_{x}^{y}\partial_s\tilde \rho^{\eta}_h(t,s)ds\ge -L^n(y-x)\\
    \frac{\tilde \rho^{\eta}_h(t,y)-\tilde \rho^{\eta}_h(t,x)}{y-x}&\ge \frac{-1}{2n\Delta t}\ge \frac{-1}{2 t^n}\ge\frac{-1}{2 t}
\end{align*}
where the last inequality follows from Lemma \ref{Lemma:lesharperestimate} and $t\le t^n$.
Hence $\tilde \rho^{\eta}_h$ satisfies the entropy condition
\begin{align}
    -\frac{\tilde \rho^{\eta}_h(t,y)-\tilde \rho^{\eta}_h(t,x)}{y-x}\le \frac{1}{2t}
\end{align}
for all $t>0, \, x<y$. We have $\tilde \rho^{\eta}_h$ converges in $\mathrm{L}^1_{\text{loc}}$ to the function $\rho^*$. Thus passing to the limit, we get that $\rho^*$ satisfies the entropy condition \eqref{eq:leentropy}. 
\end{proof}

The following theorems presents the remaining convergence results of the numerical scheme \eqref{eq:leschemecompact}. We first state the convergence of the numerical solution to a weak solution of the nonlocal model followed by the convergence of numerical solution of nonlocal model to its local counterpart. The proofs follow the same arguments as presented in \cite{kuang2023}.
\begin{lemma}
             Assume the hypotheses \ref{Hyp1}-\ref{Hyp5}, and let 
     \begin{align*}
          0<\eta\le \eta_0=\frac{c \rho_{\min}}{2w(0)L},
     \end{align*}
   where $c$ is the constant as in \eqref{assump:lequad1},   $\rho_{\min}$ and $L$ are the constants as in \eqref{assump:leinitial}. As $\eta \to\eta ^* >0$ and as $h\to0$, then the numerical solution $\rho^{\eta}_h$ converges in $\mathrm{L}^1_{\text{loc}}([0,\infty)\times \mathbb{R})$ to the weak solution $\rho ^{\eta^*}$ of the nonlocal model as defined in \eqref{eq:nonlocalweaksolution}.
\end{lemma}
\begin{theorem}
    Assume the hypotheses \ref{Hyp1}-\ref{Hyp5}, and let 
     \begin{align*}
          0<\eta\le \eta_0=\frac{c \rho_{\min}}{2w(0)L},
     \end{align*}
   where $c$ is the constant as in \eqref{assump:lequad1},   $\rho_{\min}$ and $L$ are the constants as in \eqref{assump:leinitial}. As $h\rightarrow 0$, the numerical solution $\rho^{\eta}_h$ produced by the scheme \eqref{eq:leschemecompact} converges in $\mathrm{L}^1_{\text{loc}}([0,\infty)\times \mathbb{R})$ to the weak solution $\rho ^{\eta^*}$ of the nonlocal model as defined in \eqref{eq:nonlocalweaksolution}. Further the convergence is uniform with respect to $\eta \in P=(0,\eta_0]$:
    \begin{align*}
        \lim_{h\to0}\sup_{\eta \in P}||\rho^{\eta}_h-\rho^{\eta}||_{\mathrm{L}^{1}(K)}=0
    \end{align*}
    for any bounded domain $K\subset[0,\infty)\times \mathbb{R}$.
\end{theorem}
\begin{theorem}\label{theorem:CNLTL}
    Assume the hypotheses \ref{Hyp1}-\ref{Hyp5} hold. Let $\rho^{\eta}_h$ and  $\rho^{0}_h$ denote the numerical solutions of the nonlocal and local models respectively. Then, for $0<\eta <h$ we have ,
     \begin{align}
         \rho^{\eta}_h=\rho^{0}_h.
     \end{align}
     Further, for any bounded domain $K\subset [0,\infty)\times \mathbb{R}$, we have
     \begin{align*}
          \lim_{\eta \to0}\sup_{0<h\le \eta}||\rho^{\eta}_h-\rho^{0}_h||_{\mathrm{L}^{1}(K)}=0.
     \end{align*}
\end{theorem}

\section{Numerical results}\label{sec:Exp.}
We present numerical experiments that illustrate the theoretical results established for the numerical scheme \eqref{eq:leconservativescheme}. The test cases considered here are based on  \cite{kuang2023}. Unless otherwise stated, we consider the linear velocity function given by $v(\rho)=1-\rho$ and the kernel function $\displaystyle w_{\eta}(s)=\frac{2}{\eta^2}(\eta-s)$ for $s\in[0,\eta].$ In all the experiments we consider below, $\eta= Nh$ for a positive integer $N.$ To analyze the influence of different quadrature rules  on the performance of the numerical scheme \eqref{eq:leschemecompact}, we conduct the experiments with different choices of the numerical quadrature weights described in Remark~\ref{eq:quadratureweights}. For $k=0,\cdots,N-1$,
\begin{align}\label{quadrules}
    \begin{aligned}
         &\text{ Left endpoint rule.} \quad  w_k=\frac{2(N-k)}{N^2},\\
        &\text{ Exact integration.} \quad  w_k=\frac{2(N-k)-1}{N^2},\\
        &\text{ Normalized left endpoint rule.} \quad w_k=\frac{2(N-k)}{N(N+1)}.
    \end{aligned}
\end{align}
Note that the left endpoint rule in \eqref{quadrules} does not satisfy the normalization condition. 

\par
In the following, we consider the following two sets of initial datum:
\begin{enumerate}
    \item Riemann initial data:
\begin{align}\label{id:shockwave}
    \rho_0(x)=\begin{cases}
        0.4, \ \text{ if } x<0,\\
        0.9, \ \text{ if } x>0,
    \end{cases}
\end{align} for $x \in [-1,1].$
This produces a shock wave with speed $-0.3$ given by the Rankine--Hugoniot condition. 
\item Bell-shaped initial data: 
\begin{align}\label{bellshaped}
    \rho_0(x)=0.4+0.4\exp(-100(x-0.5)^2), \ x\in\mathbb{R}.
\end{align}
\end{enumerate}

 The time step is $\Delta t=\lambda h$ with $\lambda= \frac{1}{8}$.
\subsection{Experiment 1}\label{EXP1}
\begin{figure}[htbp]

    \begin{subfigure}[b]{0.32\textwidth}
        \centering
        \caption{Exact rule}
        \includegraphics[width=\textwidth]{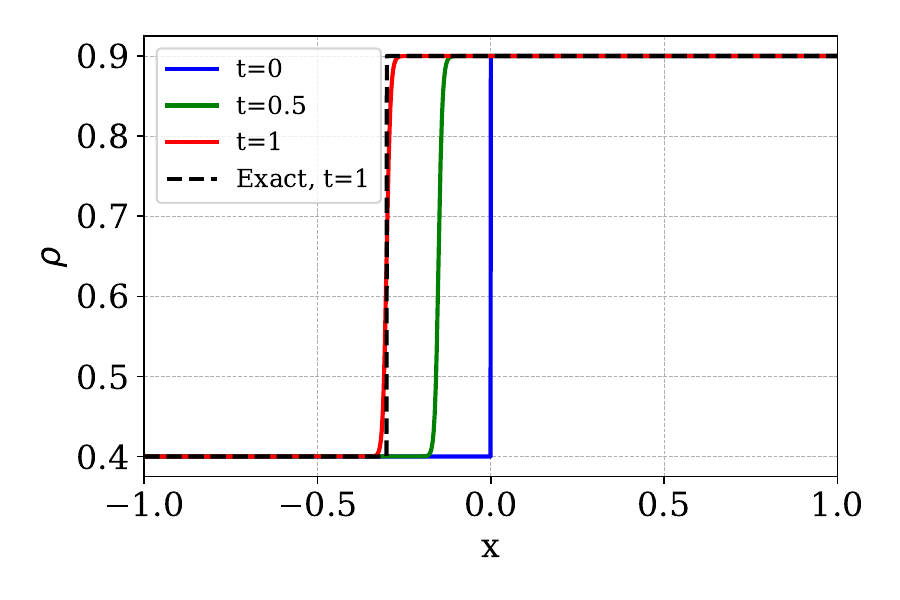}
    \end{subfigure}
    \hfill
    \begin{subfigure}[b]{0.32\textwidth}
        \centering
        \caption{Left rule}
        \includegraphics[width=\textwidth]{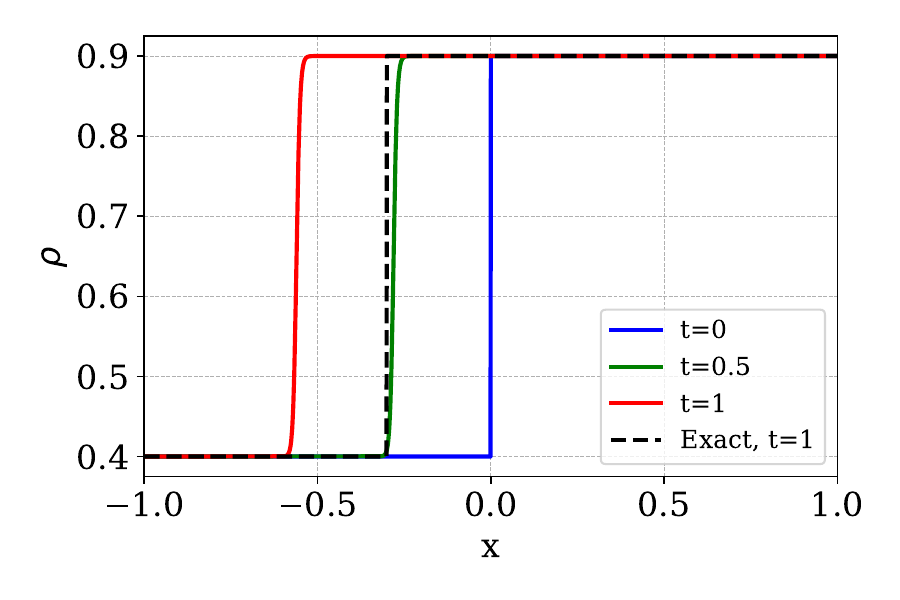}
    \end{subfigure}
    \hfill
    \begin{subfigure}[b]{0.32\textwidth}
        \centering
        \caption{Normalized left rule}
        \includegraphics[width=\textwidth]{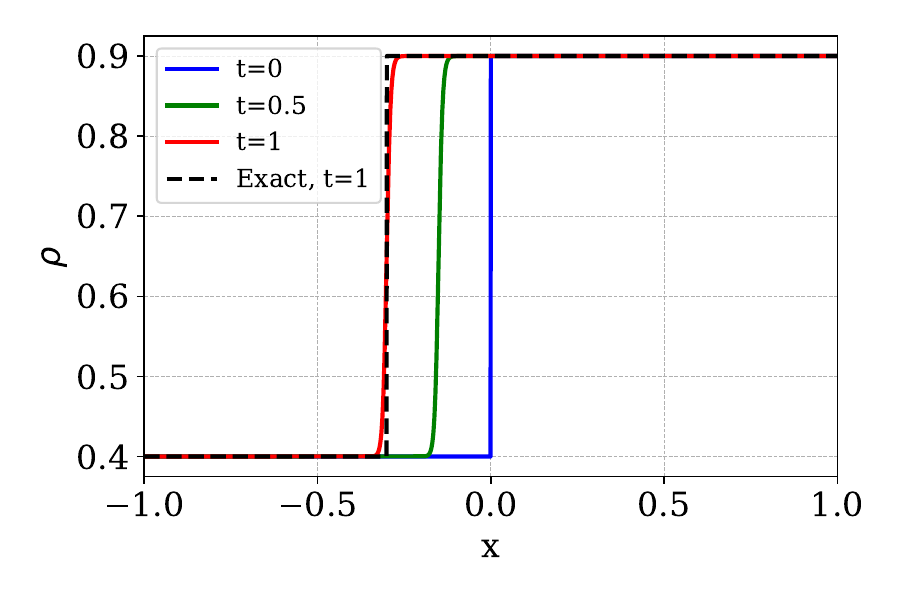}
    \end{subfigure}
\vspace{0.5cm}
\centering
    \begin{subfigure}[b]{0.32\textwidth}
        \centering
        \includegraphics[width=\textwidth]{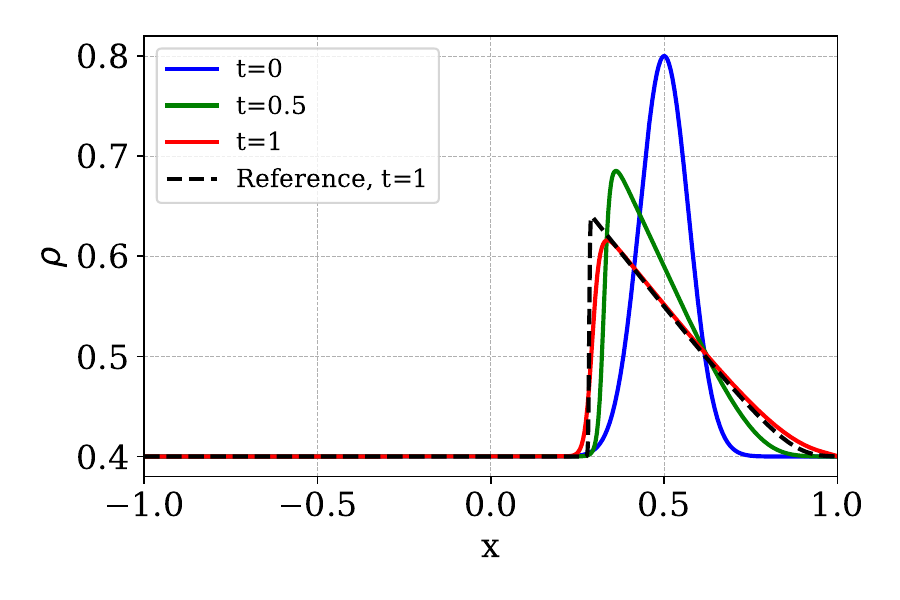}
    \end{subfigure}
    \hfill
    \begin{subfigure}[b]{0.32\textwidth}
        \centering
        \includegraphics[width=\textwidth]{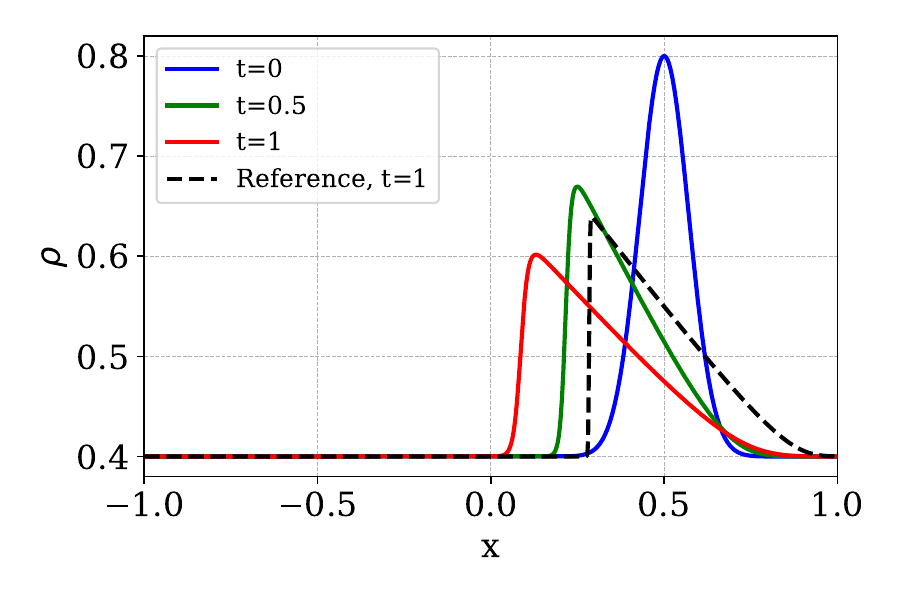}
        
    \end{subfigure}
    \hfill
    \begin{subfigure}[b]{0.32\textwidth}
        \centering
        \includegraphics[width=\textwidth]{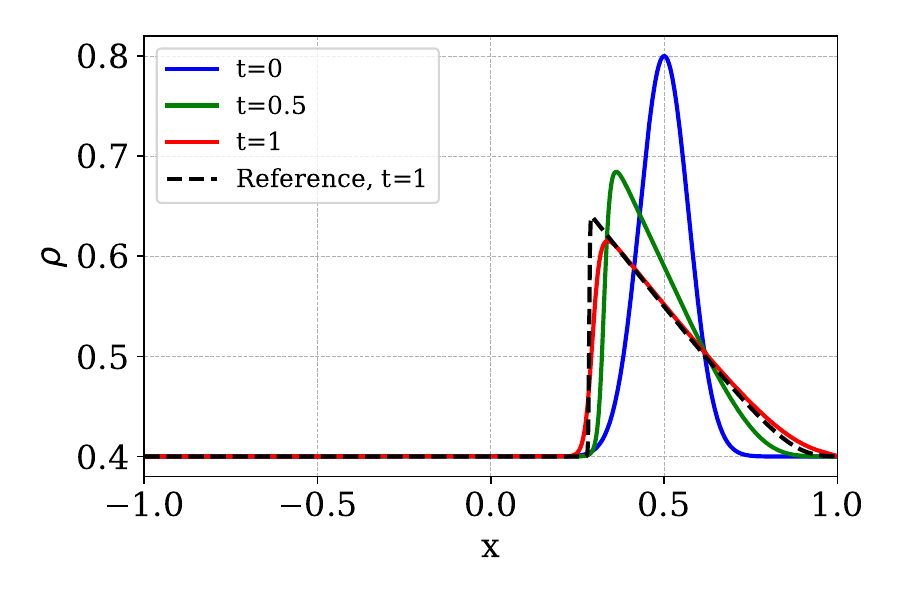}
        %
    \end{subfigure}

    \caption{Experiment \ref{EXP1}: Snapshots of numerical solution  $\rho^{\eta}_h$ at $t=0,0.5,1$ for the Riemann initial data \eqref{id:shockwave} (top) and bell-shaped data \eqref{bellshaped} (bottom) computed with $\eta=0.005$ and $h=0.001$ using three different quadrature rules. The dashed line is the exact local solution $\rho^0$ at final time $t=1$.}
    \label{Experiment1}
\end{figure}

In this experiment, we analyze the behaviour of the numerical solutions $\rho^{\eta}_h$ produced by \eqref{eq:leschemecompact} for the different choices of quadrature weights (see Remark~\ref{eq:quadratureweights}). We fix the nonlocal horizon parameter as $\eta=0.005$ and compute the numerical solutions $\rho^{\eta}_h$ with a mesh size of $h=0.001$ up to the final time $T=1$. For each quadrature rule, the snapshots of the numerical solution at times $t=0,\frac{T}{2},T$, are presented together with the exact solution of the local model $\rho^0$ in Figure \ref{Experiment1}. Since the nonlocal horizon parameter $\eta$ is sufficiently small, the nonlocal solution is expected to be close to the local solution $\rho^0$ at time $t=T$. We observe that with the normalized left endpoint rule and the exact integration rule, the numerical solutions $\rho^{\eta}_h$ to the nonlocal problem  give accurate approximations of the local solution $\rho^0.$ On the other hand, with the left endpoint rule, the numerical solution $\rho^{\eta}_h$ exhibits an incorrect solution profile. 

\subsection{Experiment 2}\label{EXP2}
\begin{figure}[htbp]
    \centering
    
    \begin{subfigure}[b]{0.31\textwidth}
        \centering
        \caption{Exact rule}
        \includegraphics[width=\textwidth]{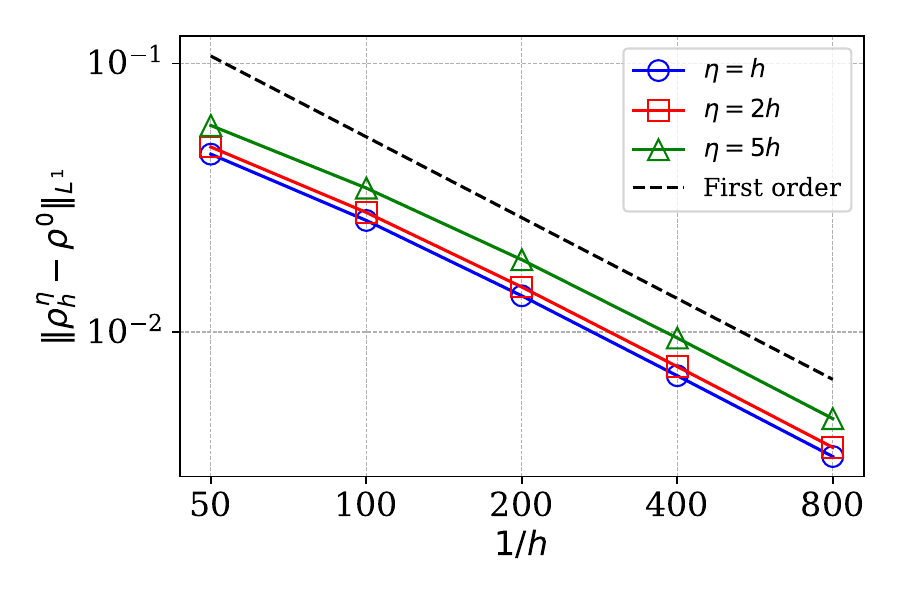}
    \end{subfigure}
    \hfill
    \begin{subfigure}[b]{0.31\textwidth}
        \centering
          \caption{Left rule}
        \includegraphics[width=\textwidth]{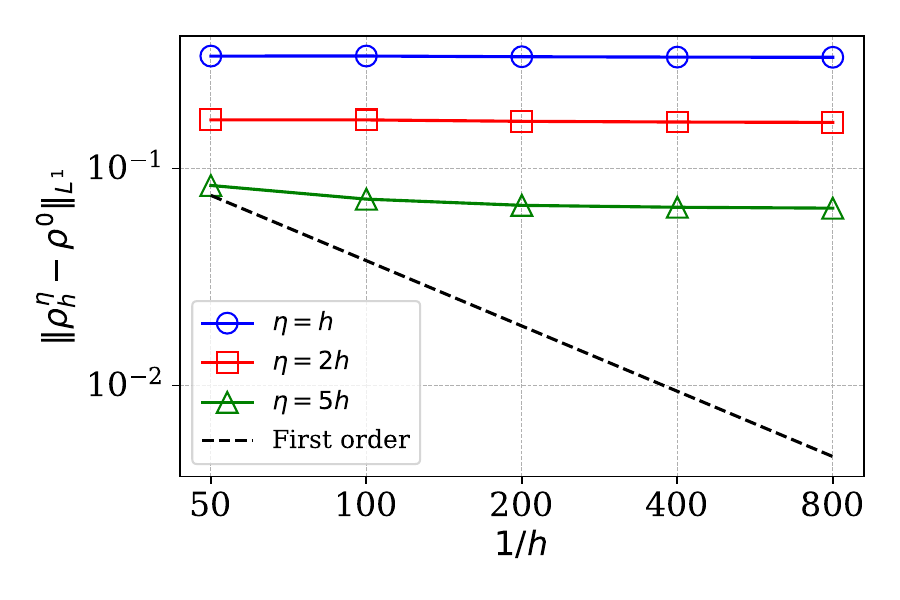}
    \end{subfigure}
    \hfill
    \begin{subfigure}[b]{0.31\textwidth}
        \centering
        \caption{Normalized left rule}
        \includegraphics[width=\textwidth]{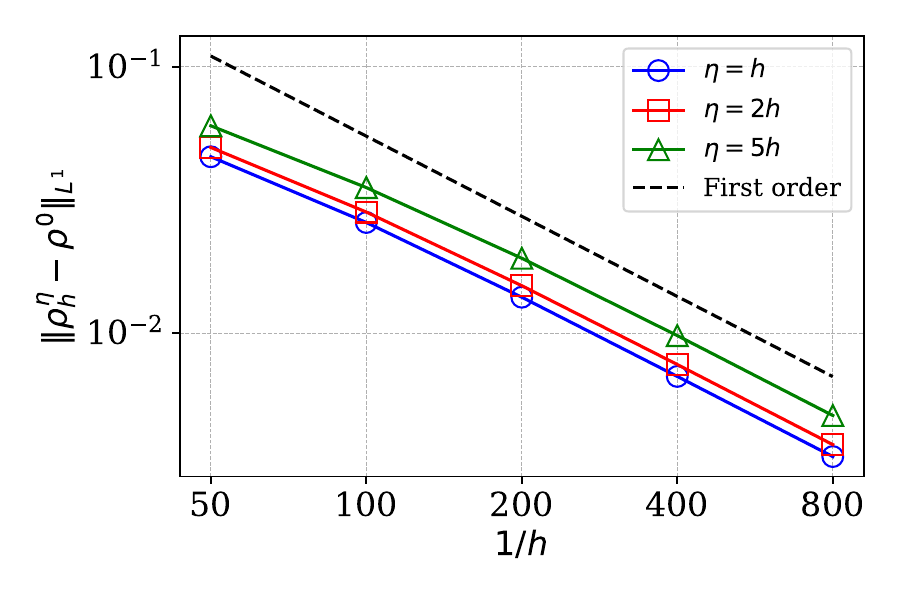}
    \end{subfigure}

 \vspace{0.5cm} 
\begin{subfigure}[b]{0.31\textwidth}
        \centering
      
        \includegraphics[width=\textwidth]{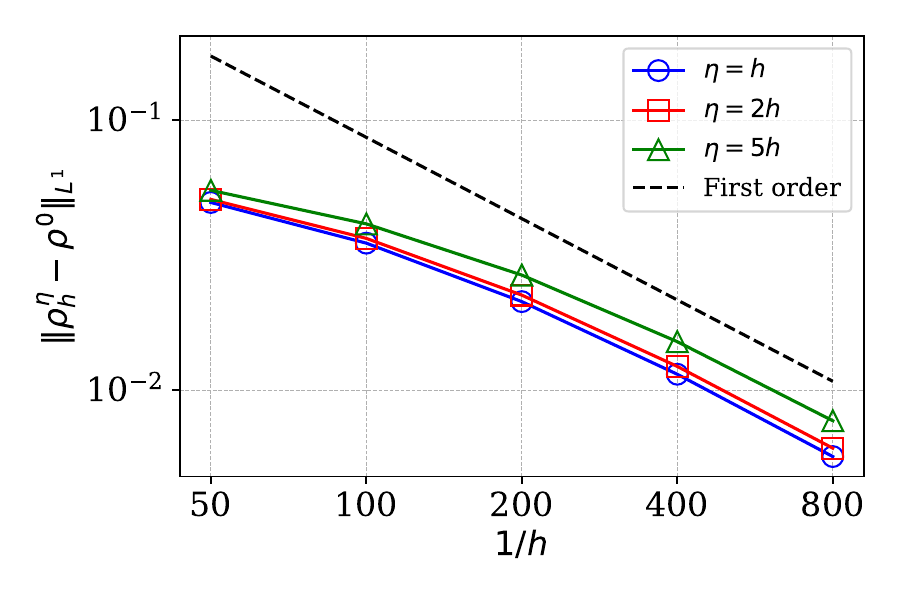}
    \end{subfigure}
    \hfill
    \begin{subfigure}[b]{0.31\textwidth}
        \centering    
        \includegraphics[width=\textwidth]{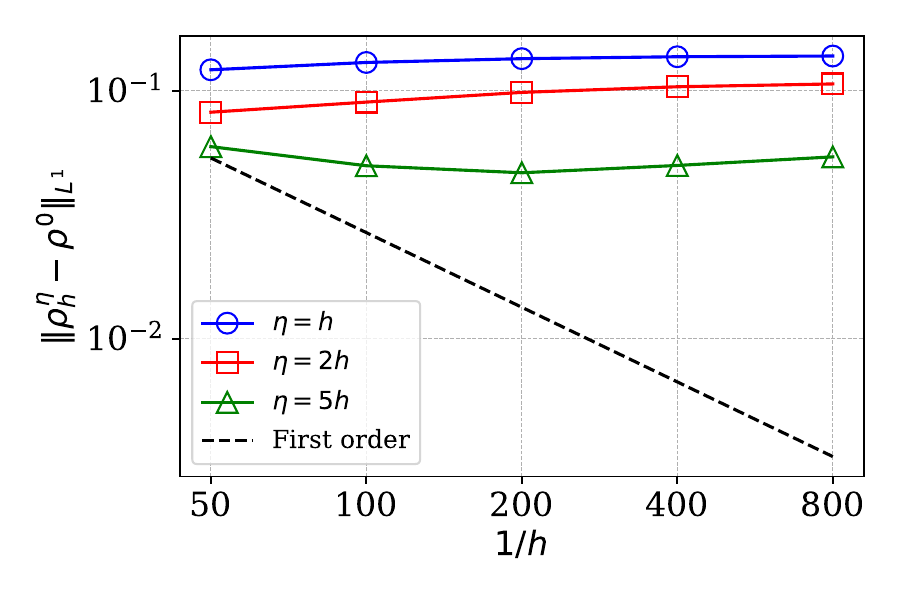}
    \end{subfigure}
    \hfill
    \begin{subfigure}[b]{0.31\textwidth}
        \centering
        \includegraphics[width=\textwidth]{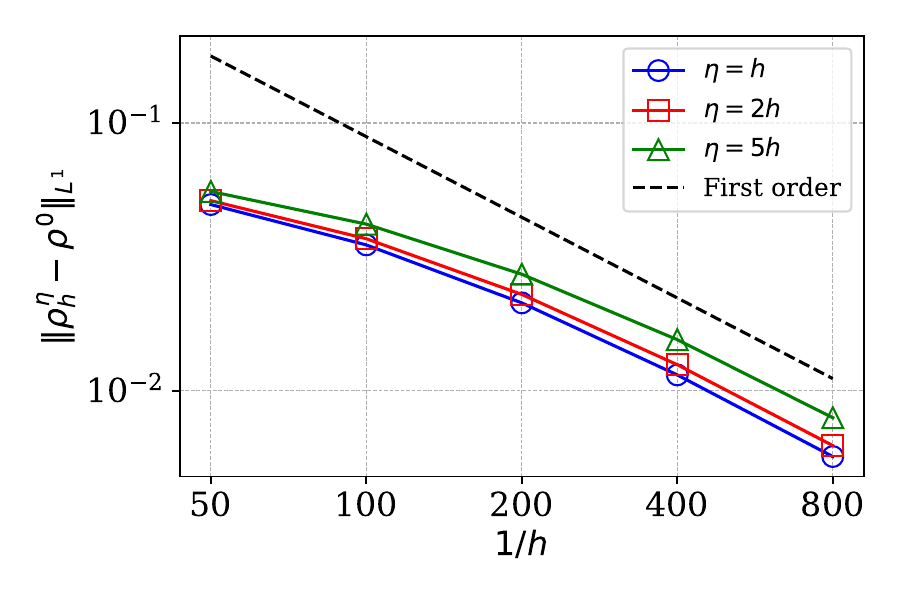}
    \end{subfigure}

   \caption{Experiment \ref{EXP2}: Convergence of $\rho^{\eta}_h$ to the local solution $\rho^0$ for shock initial data \eqref{id:shockwave} (top) and bell-shaped data \ref{bellshaped} (bottom). The $\mathrm{L}^1$ error $\|\rho^{\eta}_h-\rho^0\|_{\mathrm{L}^1}$ at $T=0.5$ is plotted against $h^{-1}$ in log-log scale along the limiting paths $\eta=h,2h,3h$ and the dashed line has slope -1. }
    
    \label{Experiment2}
\end{figure}

Next, we examine the asymptotic preserving property of the scheme \eqref{eq:leschemecompact}, namely the convergence of the numerical solution $\rho^{\eta}_h$ of the nonlocal model to the entropy solution $\rho^0$ of the local LWR model when both the nonlocal horizon parameter $\eta$ and the mesh parameter $h$ tends to zero simultaneously. We fix the ratio $N=\frac{\eta}{h}$ and then refine the mesh so that $\eta=Nh\rightarrow0$ as $h\rightarrow0$. We consider $N=1,2,5$ and compute the nonlocal numerical solution $\rho^{\eta}_h$ up to the final time $T=0.5$. The discrete $\mathrm{L}^1-$error of the numerical solution with respect to the local solution is measured as 
\begin{align*}
    E(h) :=\|\rho^{\eta}_h-\rho^0\|_{\mathrm{L}^1},
\end{align*}
and the experimental order of convergence is computed as
\begin{align*}
    p=\frac{\log (E(h_1)/E(h_2))}{\log(h_1/h_2)}.
\end{align*}
For each initial datum and for each of the quadrature rules, the error $E(h)$ is plotted against $h^{-1}$ in log-log scale for $\eta=h,2h,3h.$ The results are shown in Figure \ref{Experiment2}. It is observed that the normalized left endpoint rule and the exact rule exhibits linear decay of errors for all three values of $N$. However in the case of left endpoint rule, the error does not decrease as $h\rightarrow0$ but stagnates at a level of order $10^{-1}$ for both initial data and $\eta=Nh$ for $N=1,2,5$. 

\subsection{Experiment 3}\label{EXP3}
\begin{figure}[htbp]
    \centering
    \begin{subfigure}[b]{0.32\textwidth}
        \centering
         \caption{Exact rule}
        \includegraphics[width=\textwidth]{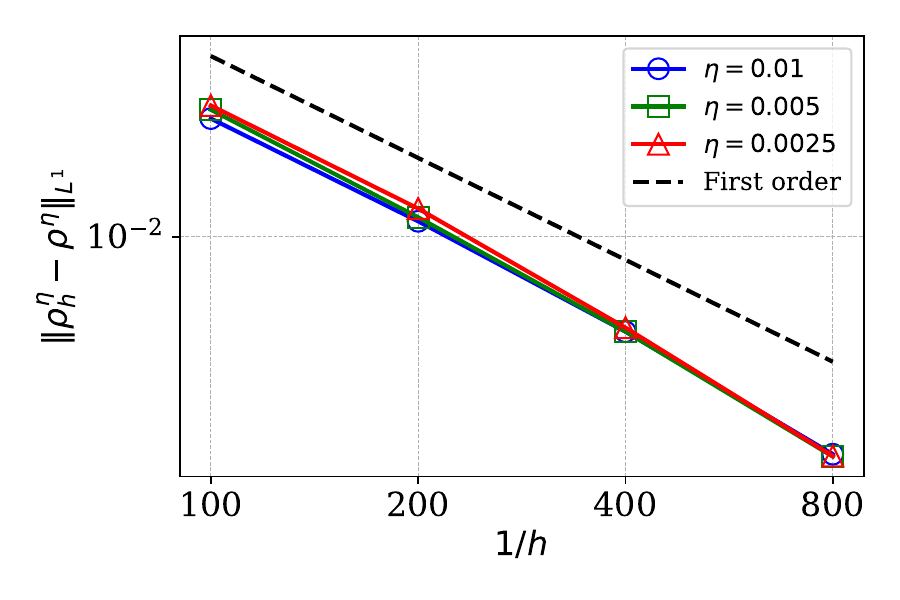}
    \end{subfigure}
    \hfill
    \begin{subfigure}[b]{0.32\textwidth}
        \centering
        \caption{Left rule}
        \includegraphics[width=\textwidth]{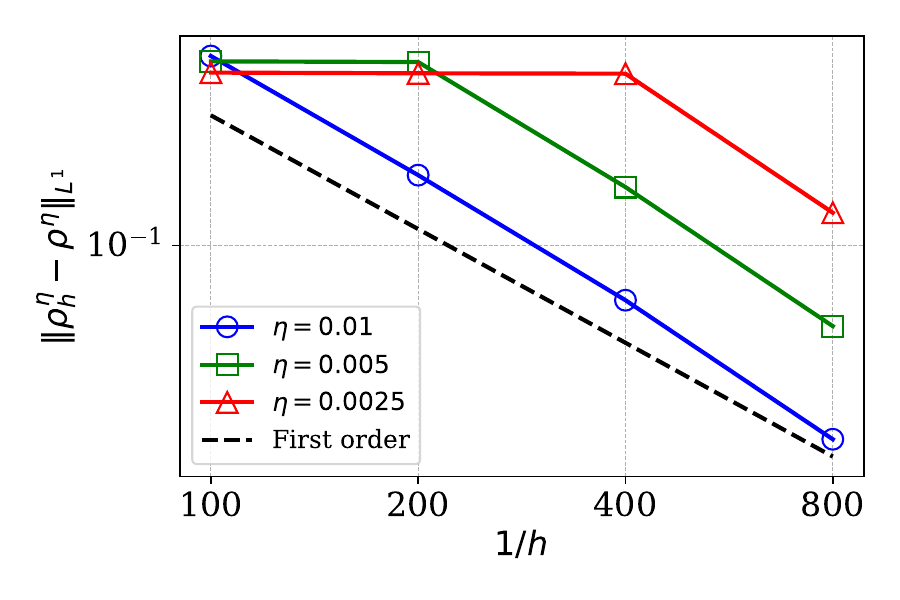}
    \end{subfigure}
    \hfill
    \begin{subfigure}[b]{0.32\textwidth}
        \centering
        \caption{Normalized Left rule}
        \includegraphics[width=\textwidth]{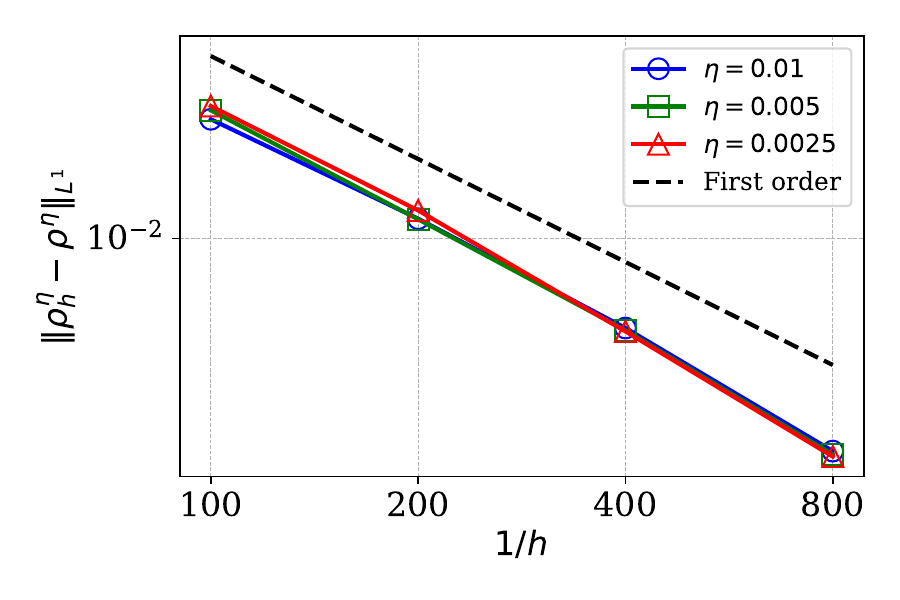}
    \end{subfigure}

     \vspace{0.5cm} 
         \begin{subfigure}[b]{0.32\textwidth}
        \centering
        \includegraphics[width=\textwidth]{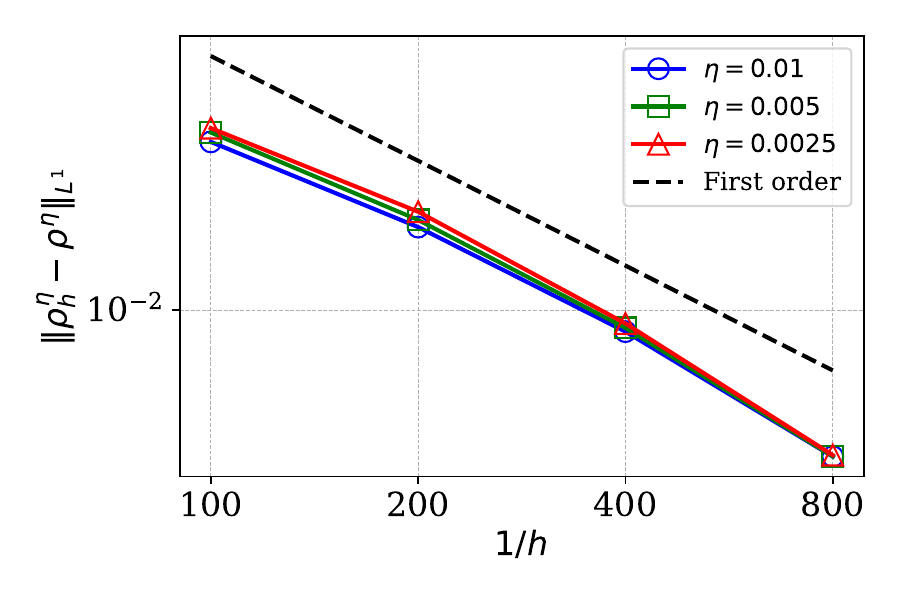}
    \end{subfigure}
    \hfill
    \begin{subfigure}[b]{0.32\textwidth}
        \centering
        \includegraphics[width=\textwidth]{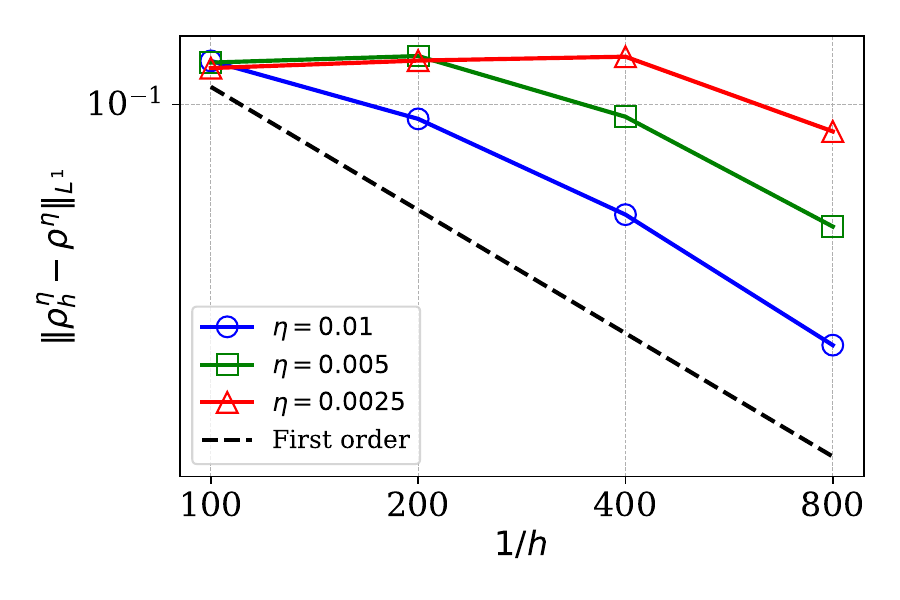}
    \end{subfigure}
    \hfill
    \begin{subfigure}[b]{0.32\textwidth}
        \centering
        \includegraphics[width=\textwidth]{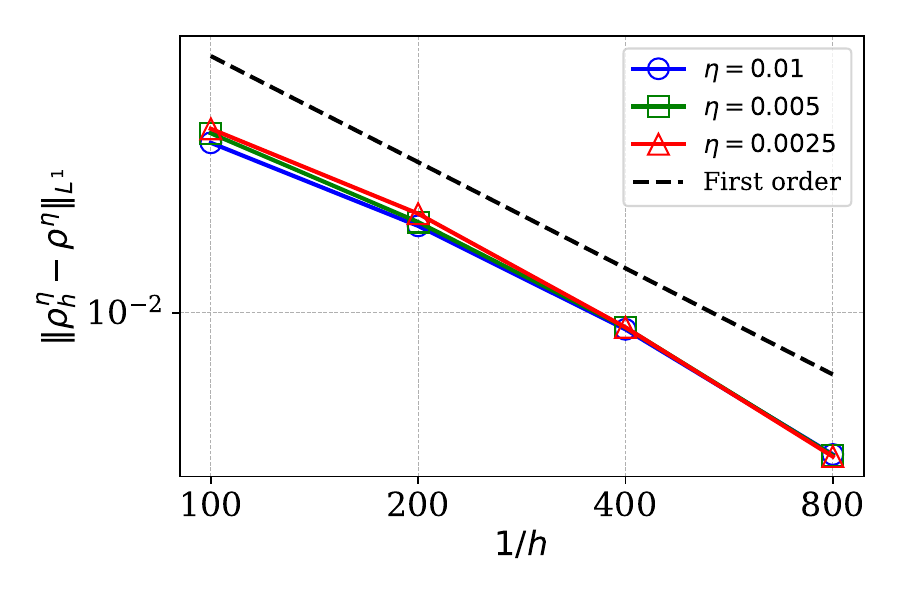}
        
    \end{subfigure}

    \caption{Experiment \ref{EXP3}: Convergence of $\rho^{\eta}_h$ to the nonlocal solution $\rho^\eta$ as $h\to 0$ with $\eta$ fixed for the shock initial data \eqref{id:shockwave} (top) and bell-shaped initial data \eqref{bellshaped} (bottom). The $\mathrm{L}^1$ error  $\|\rho^{\eta}_h-\rho^\eta\|_{\mathrm{L}^1}$ at $T=0.5$ is plotted against $h^{-1}$ in log-log scale for $\eta=0.01,0.005,0.0025$, and the reference solution $\rho^\eta$ is computed with the same scheme on a fine mesh with $h_{\mathrm{ref}}=0.01\times 2^{-5}$. Here, the dashed line has slope $-1$.}
    \label{Experiment3}
\end{figure}

In this experiment, we fix the nonlocal horizon parameter $\eta$ and  test the convergence of the numerical solution $\rho^{\eta}_h$ to the solution of the nonlocal model $\rho^{\eta}$ as $h\rightarrow 0,$ and in particular, examine whether this convergence is uniform with respect to $\eta$. We consider, for each fixed  $\eta \in \{0.01,0.005,0.0025\},$  the numerical solutions $\rho^{\eta}_h$ evolved up to the final time $T=0.5$. Whenever  $\eta <h,$ the numerical scheme \eqref{eq:leschemecompact} reduces to the scheme  for the local problem by Theorem \ref{theorem:CNLTL}. A reference solution is calculated with the same scheme and quadrature rules \eqref{quadrules} on a fine grid with $h_{\text{ref}}=0.01\times2^{-5}$. For each initial data, the $\mathrm{L}^1$ error $E_{\eta}(h)$ corresponding to mesh sizes $h=0.01,0.005,0.0025,0.00125$ is plotted against $h^{-1}$ in log-log scale for the above mentioned values of $\eta$ and the results are displayed in Figure \ref{Experiment3}. We observe that for the normalized left endpoint rule and the exact integration rule, the errors decreases linearly with respect to $h$ for all three choices of $\eta$. However, in the case of left endpoint rule, the error stagnates when $\eta \le h$ for all choices of $\eta$. Further the convergence becomes slower as $\eta \rightarrow0$. 

\subsection{Experiment 4}\label{EXP4}
\begin{figure}[htbp]
    \centering
    \begin{subfigure}[b]{0.32\textwidth}
        \centering
        \caption{Linear kernel}
        \includegraphics[width=\textwidth]{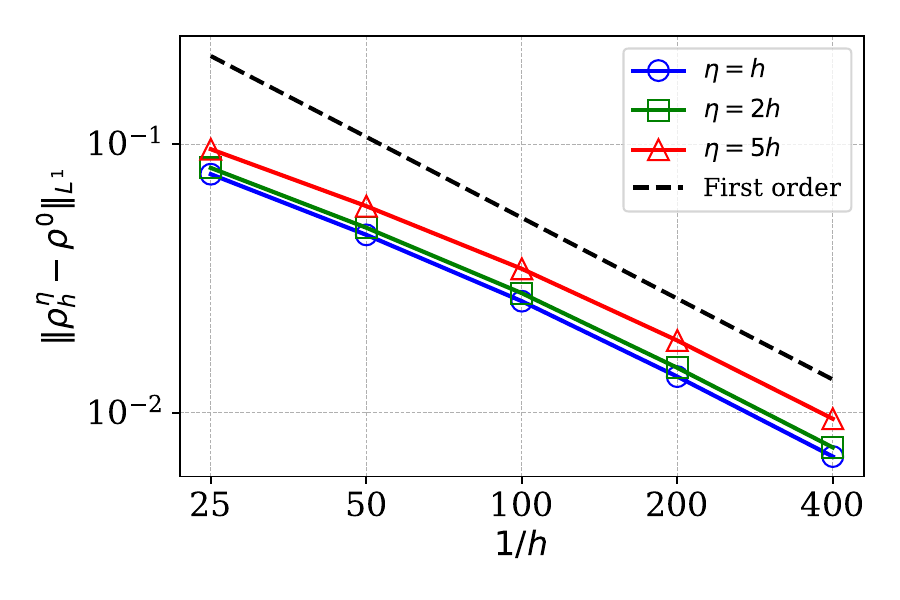}
    \end{subfigure}
    \hfill
    \begin{subfigure}[b]{0.32\textwidth}
        \centering
        \caption{Exponential kernel}
        \includegraphics[width=\textwidth]{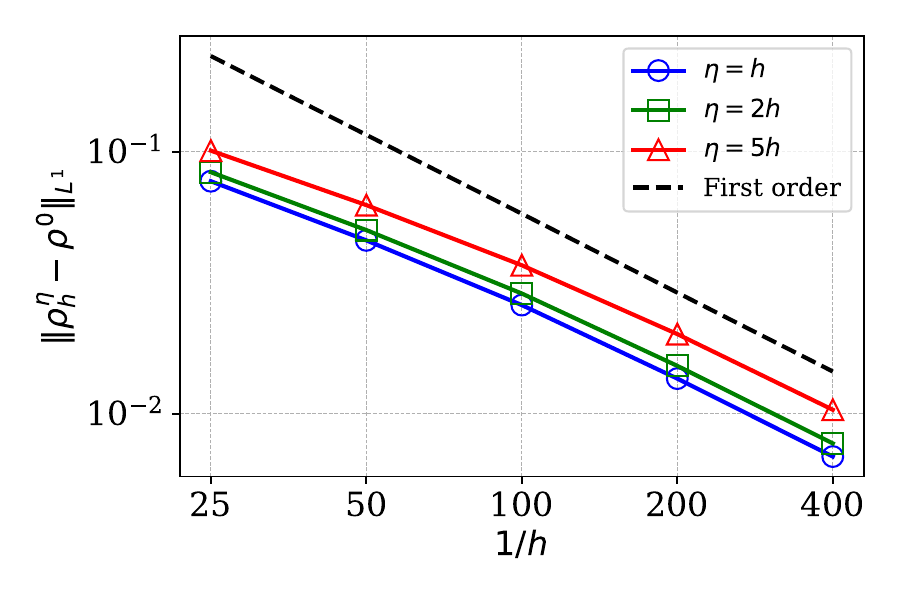}
    \end{subfigure}
    \hfill
    \begin{subfigure}[b]{0.32\textwidth}
        \centering
        \caption{Constant kernel}
        \includegraphics[width=\textwidth]{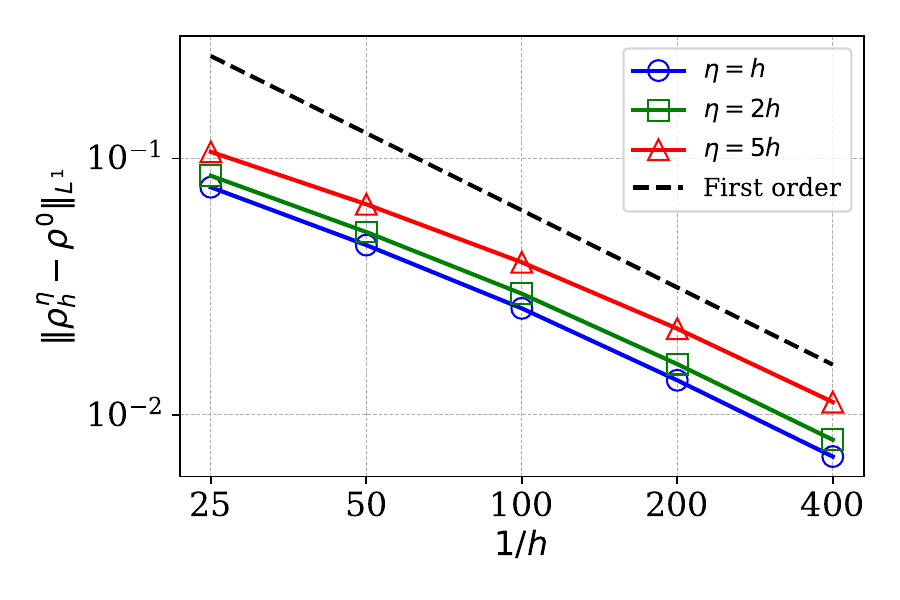}
    \end{subfigure}

    \vspace{0.5cm} 
\begin{subfigure}[b]{0.32\textwidth}
        \centering
        \includegraphics[width=\textwidth]{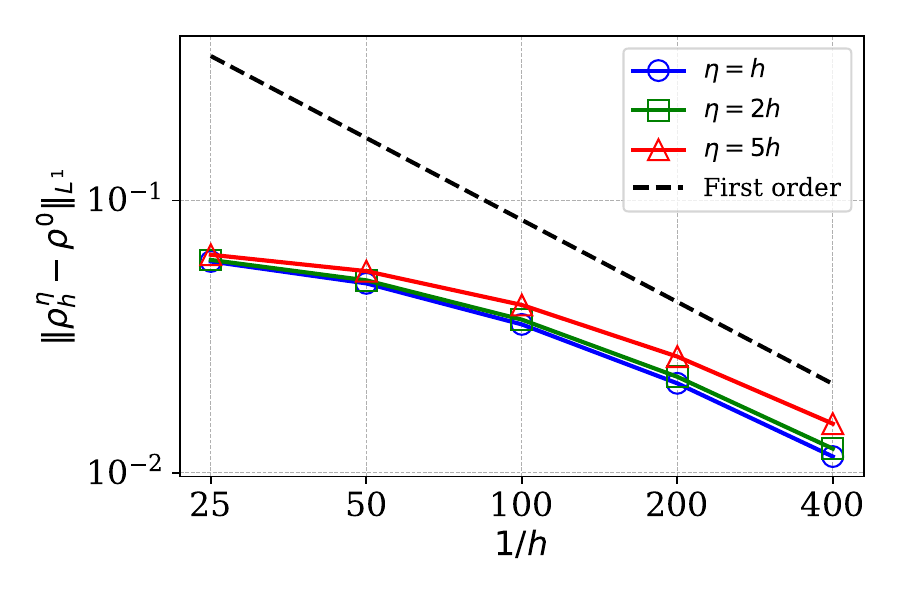}
        
    \end{subfigure}
    \hfill
    \begin{subfigure}[b]{0.32\textwidth}
        \centering
        
        \includegraphics[width=\textwidth]{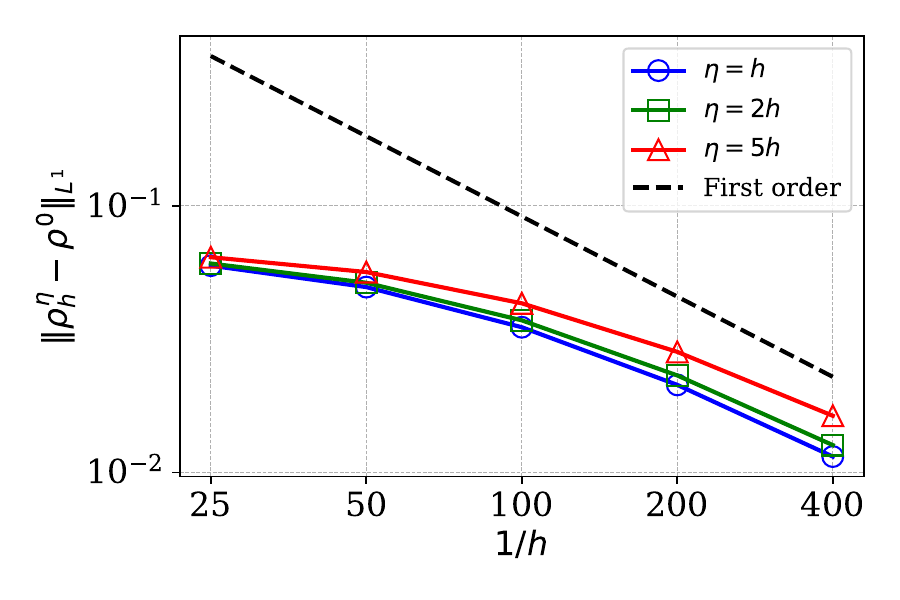}
    \end{subfigure}
    \hfill
    \begin{subfigure}[b]{0.32\textwidth}
        \centering
        \includegraphics[width=\textwidth]{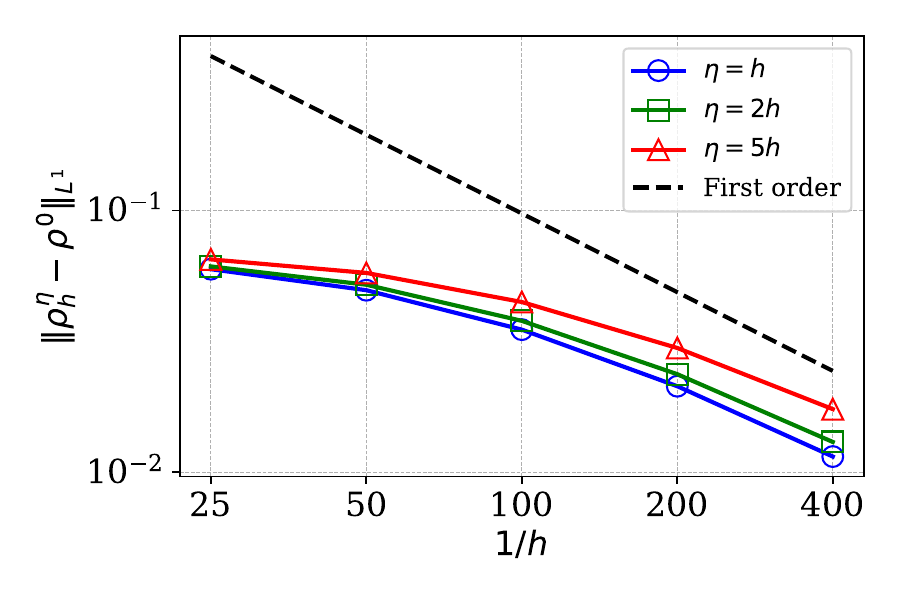}
    \end{subfigure}
    \caption{Experiment \ref{EXP4}: Convergence of $\rho^{\eta}_h$ to the local solution $\rho^0$ for the shock initial data \eqref{id:shockwave} (top) and bell-shaped initial data \eqref{bellshaped} (bottom) for different kernel functions using the exact quadrature weight. The $\mathrm{L}^1$ error $\|\rho^{\eta}_h-\rho^0\|_{\mathrm{L}^1}$ at $T=0.5$ is plotted against $h^{-1}$ in log-log scale along $\eta=h,2h,5h$. The dashed line has slope $-1$.}
    \label{Experiment4}
\end{figure}

We examine the convergence of the scheme to the local solution for different choices of kernels. To do this, we consider the following choices of kernel:
\begin{itemize}
    \item Linear kernel. $w_\eta(s)=\displaystyle\frac{2(\eta-s)}{\eta^2}$ 
    \item Exponential kernel. $w_\eta(s)=\displaystyle\frac{e^{-s/\eta}}{\eta(1-e^{-1})}$
    \item Constant kernel. $w_\eta(s)=\displaystyle \frac{1}{\eta},$
\end{itemize}
for $s\in[0,\eta]$. In all the three cases, we use the exact quadrature weights $\displaystyle w_k=\int_{kh}^{(k+1)h}w_\eta(s)\,ds$ and these weights are given, respectively, by
\begin{align*}
    w_k=\frac{2(N-k)-1}{N^2}, 
\, \, w_k=\frac{e^{-k/N}-e^{-(k+1)/N}}{1-e^{-1}}, \, \, w_k=\frac{1}{N}
\end{align*}
for $k=0,\cdots,N-1$. The first two kernels are strictly decreasing and satisfy the assumptions of our analysis. As in Experiment \ref{EXP2}, we take $N=1,2,5$ and compute the numerical solution $\rho^{\eta}_h$ upto final time $T=0.5$. In Figure~\ref{Experiment4}, the error \( \|\rho_h^{\eta}-\rho^0\|_{\mathrm{L}^1} \) is shown together with the exact solution and is also plotted against \(h^{-1}\) on a log-log scale. For all three choices of kernel, the error decreases as \(h\to 0\), and first-order convergence is observed in all cases for both sets of initial data. In particular, the scheme is observed to converge for the constant kernel which suggests that the convergence result may hold under weaker assumptions on the kernel than that of those required in our analysis.

\subsection{Experiment 5}\label{EXP5}
\begin{figure}[htbp]
    \centering
    \begin{subfigure}[b]{0.32\textwidth}
        \centering
        \caption{$v(\rho)=1-\rho$}
        \includegraphics[width=\textwidth]{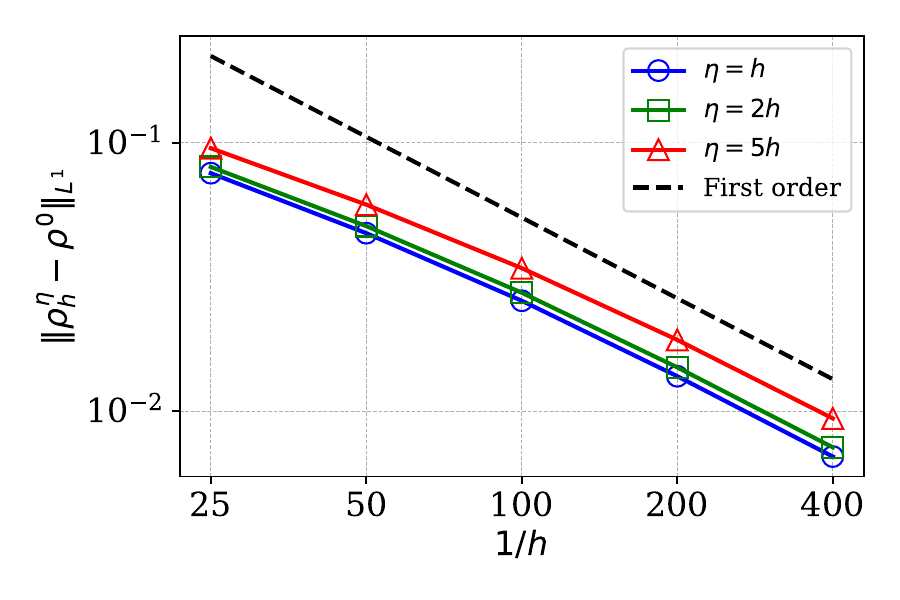}
    \end{subfigure}
    \hfill
    \begin{subfigure}[b]{0.32\textwidth}
        \centering
          \caption{$v(\rho)=e^{-\rho}$}
        \includegraphics[width=\textwidth]{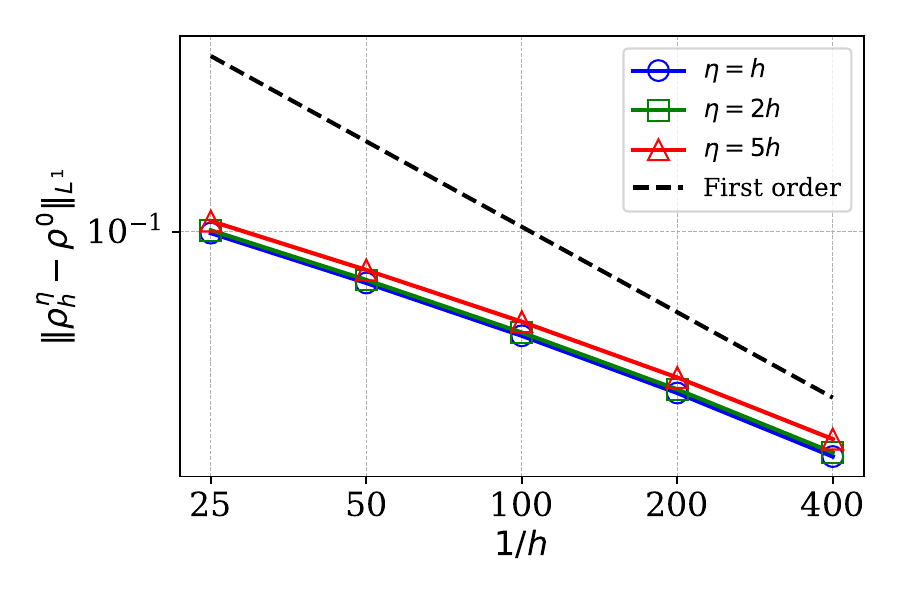}
    \end{subfigure}
    \hfill
    \begin{subfigure}[b]{0.32\textwidth}
        \centering
        \caption{ $v(\rho)=(1-\rho)^4$}
        \includegraphics[width=\textwidth]{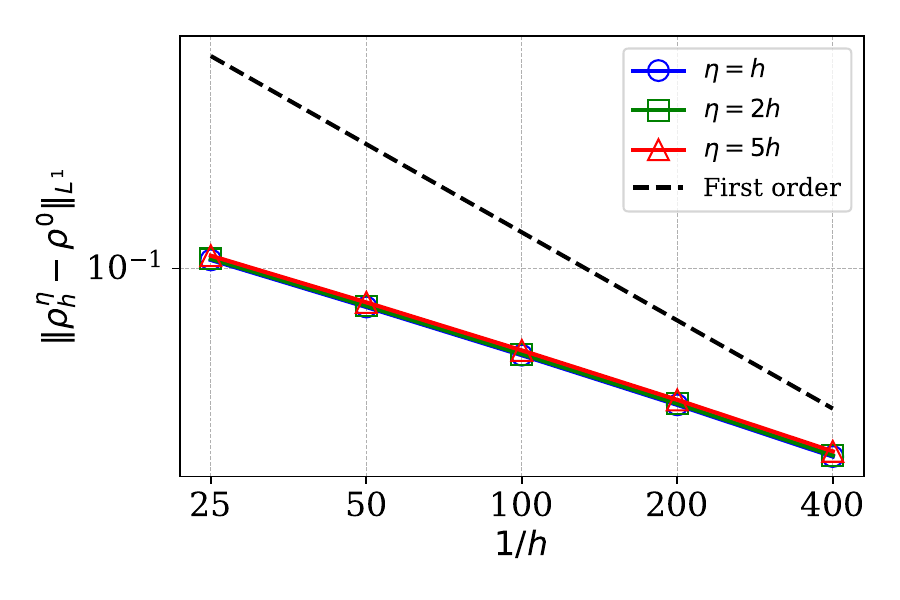}
    \end{subfigure}

\vspace{0.5cm} 
\begin{subfigure}[b]{0.32\textwidth}
        \centering
        \includegraphics[width=\textwidth]{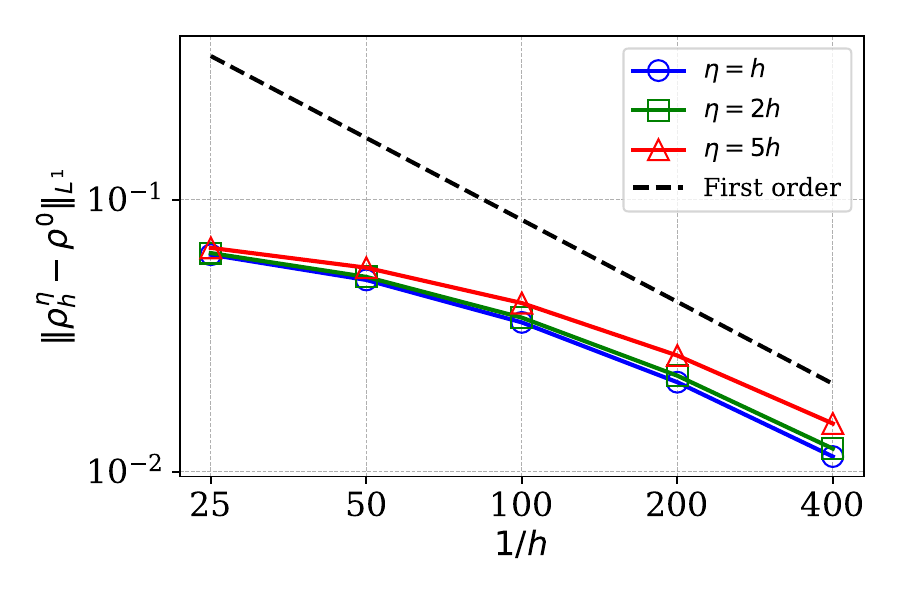}
         
    \end{subfigure}
    \hfill
    \begin{subfigure}[b]{0.32\textwidth}
        \centering
       
        \includegraphics[width=\textwidth]{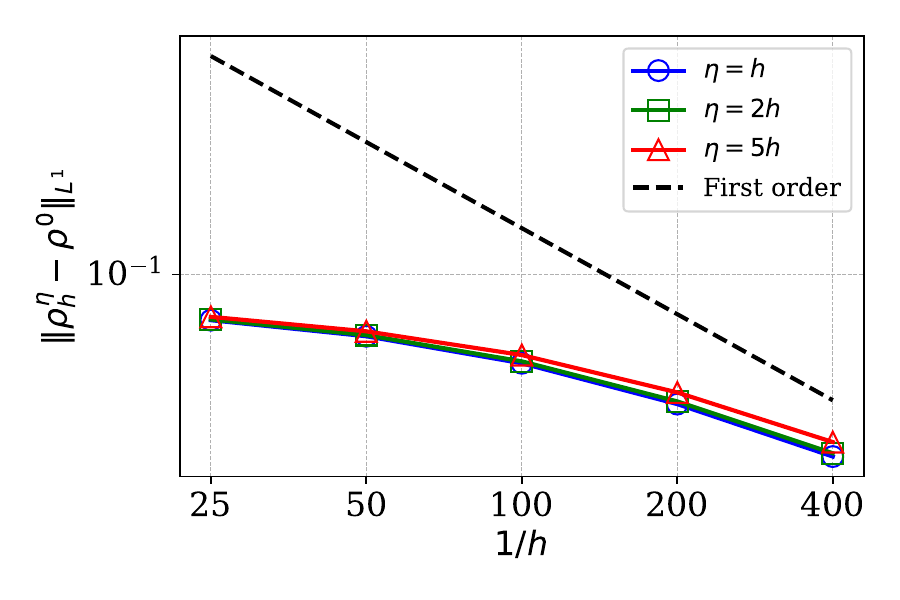}
       
    \end{subfigure}
    \hfill
    \begin{subfigure}[b]{0.32\textwidth}
        \centering
        \includegraphics[width=\textwidth]{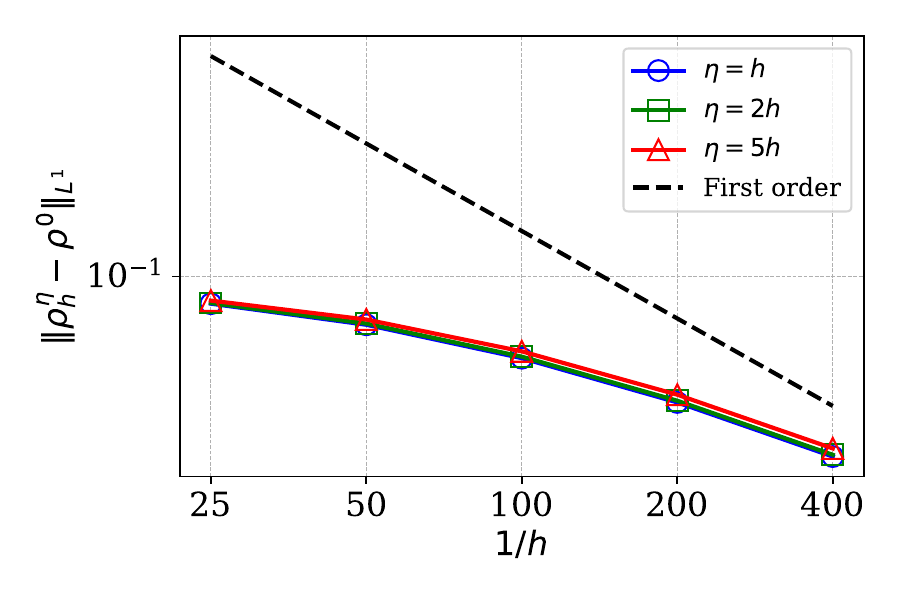}
    \end{subfigure}

    \caption{Experiment \ref{EXP5}: Convergence of $\rho^{\eta}_h$ to the local solution $\rho^0$ for the shock initial data \eqref{id:shockwave} (top) and bell-shaped initial data \eqref{bellshaped} for different velocity functions using the exact quadrature weight. The $\mathrm{L}^1$ error $\|\rho^{\eta}_h-\rho^0\|_{\mathrm{L}^1}$ at $T=0.5$ is plotted against $h^{-1}$ in log-log scale along $\eta=h,2h,5h$ and the reference solution $\rho^0$ is computed by the Godunov scheme. Here, the dashed line represents slope $-1$ line.}
    \label{Experiment5}
\end{figure}

In this experiment, we test the scheme with nonlinear velocity functions. In addition to the linear velocity $v(\rho)=1-\rho$, we consider the following velocity functions that are commonly used in traffic modelling, 
\begin{itemize}
    \item Underwood \cite{underwood1960speed}: $v(\rho)=e^{-\rho}$,
    \item Krystek \cite{krystek1980syntctyczny}: $v(\rho)=(1-\rho)^4$.
\end{itemize}
We use the linear decreasing kernel with exact quadrature weights. Set $\eta=Nh$ with $N=1,2,5$ and the $\mathrm{L}^1-$ error in the numerical solutions evolved up to time $T=0.5$ are shown in Figure \ref{Experiment5}. The reference local solution $\rho^0$ is computed numerically using the Godunov scheme on a fine mesh. We observe that the scheme converges to the local solution in all the three cases.

\newpage
\appendix
\section{Appendix}
\begin{lemma}\label{lemma:fnondecreasing}
    Assume that
    \begin{align}\label{eq:handLbound}
        0<h\le \frac{1}{8L} \,\ \mbox{ and } 0<\lambda\le\frac{1}{8}.
    \end{align}
    Then the function $f$, defined by
    \begin{align*}
   f(r_{j-1}^{n},r_j^{n},r_{j+1}^{n})=c_{-1}r_{j-1}^{n}+c_0r_j^{n}+c_1r_{j+1}^{n}+\frac{\lambda P^2}{8(1+\lambda Lh)},
    \end{align*}
    where $P=r_{j-1}^{n}+2r_{j}^n+r_{j+1}^{n}$, is non-decreasing in each of its arguments $r_{j-1}^n,r_j^n,r_{j+1}^n$.
\end{lemma}
\begin{proof}

   Computing the partial derivatives of $f$ and
    using \eqref{eq:Pbound} and \eqref{eq:cbounds}, together with \eqref{eq:handLbound} we get,
    \begin{align*}
         \frac{\partial f}{\partial r_{j-1}^{n}}&=c_{-1}+\frac{2\lambda P}{8(1+\lambda Lh)}
            \ge \frac{1-8\lambda}{4(1+\lambda Lh)(1-\lambda)^2}\ge 0,\\
            \frac{\partial f}{\partial r_j^n}&=c_0+\frac{\lambda P}{2(1+\lambda Lh)}\ge\frac{1-6\lambda}{2(1-\lambda)^2(1+\lambda Lh)}\ge 0,\\
            \frac{\partial f}{\partial r_{j+1}^{n}}&=c_{1}+\frac{2\lambda P}{8(1+\lambda Lh)}\ge \frac{1-7\lambda -2\lambda^2}{4(1+\lambda)(1-\lambda)}-\frac{\lambda Lh}{(1+\lambda Lh)}\ge0.
    \end{align*}
    
        This completes the proof.
\end{proof}

\section{Appendix}\label{appendixbasiclemma}
Proof of Lemma ~\ref{lemma:basiclemma}: Since $0\le a,b\le1$ and $\displaystyle \lambda\le \half$, we have
    \begin{align*}
        1-2\lambda\le 1-2\lambda+2\lambda a \le1 \ \mbox{ and }\  1-\lambda\le 1+\lambda(a-b)\le 1+\lambda,
    \end{align*}
    which implies
    \begin{align*}
        \frac{1-2\lambda}{1+\lambda}\le \frac{1-2\lambda+2\lambda a}{1+\lambda(a-b)}\le\frac{1}{1-\lambda},
    \end{align*}
    and therefore, 
    \begin{align}
        \frac{1-2\lambda}{4(1+\lambda)}\le A(a,b)\le\frac{1}{4(1-\lambda)}.
    \end{align}
    Since $\rho_{\min}\le \rho_{j+k}^n\le 1 $ for all $k =-1,\cdots,N$, we get  
    \begin{align}
        2\rho_{\min}\le S_{j}\le 2.
    \end{align}
\bibliographystyle{siam}
\bibliography{Ref}
\end{document}